\pdfoutput=1%
\documentclass[journal,twoside,web]{00_setup/ieeecolor}
\usepackage{00_setup/generic}
\usepackage{cite}
\usepackage{amsmath,amssymb,amsfonts}
\usepackage{algorithmic}
\usepackage{graphicx}
\usepackage{algorithm,algorithmic}
\usepackage{hyperref}
\hypersetup{hidelinks=true}
\usepackage{textcomp}

\usepackage{epsfig} %

\usepackage{glossaries}

\usepackage{cite}

\usepackage{balance}
\newacronym{lq}{LQ}{linear quadratic}
\newacronym{ct}{CT}{continuous-time}
\newacronym{dt}{DT}{discrete-time}
\newacronym[plural=FNEs,firstplural=feedback Nash equilibria,longplural=feedback Nash equilibria]{fne}{FNE}{feedback Nash equilibrium}
\newacronym{lqr}{LQR}{linear quadratic regulator}
\newacronym{pg}{PG}{policy gradient}
\glsdisablehyper

\newtheorem{theorem}{Theorem}
\newtheorem{definition}{Definition}
\newtheorem{lemma}{Lemma}
\newtheorem{remark}{Remark}
\newtheorem{proposition}{Proposition}
\newtheorem{corollary}{Corollary}

\newtheorem{assumption}{Assumption}

\DeclareMathOperator{\tr}{Tr}
\DeclareMathOperator{\vect}{vec}

\newcommand{\Cs}{\mathbb{C}_{\mathrm{s}}} %

\def\BibTeX{{\rm B\kern-.05em{\sc i\kern-.025em b}\kern-.08em
    T\kern-.1667em\lower.7ex\hbox{E}\kern-.125emX}}

\begin{document}

\title{On Policy Gradient Dynamics in Linear~Quadratic Games}
\author{Felix Thömmes, \IEEEmembership{Graduate Student Member, IEEE}, Lucas Günther, Karl Handwerker, Balint Varga, \IEEEmembership{Member, IEEE}, and Sören Hohmann, \IEEEmembership{Senior Member, IEEE}
\thanks{This work has been submitted to the IEEE for possible publication. Copyright may be transferred without notice, after which this version may no longer be accessible. \textit{(Corresponding author: Felix Thömmes.)}}
\thanks{The authors are with the Institute of Control Systems, Karlsruhe Institute of Technology, 76131 Karlsruhe, Germany (e-mail: \{felix.thoemmes, lucas.guenther, karl.handwerker, balint.varga2, soeren.hohmann\}@kit.edu).}}
\maketitle
\thispagestyle{headings}%

\begin{abstract}
This paper analyzes \gls{pg} dynamics in infinite-horizon general-sum \gls{lq} games with continuous- or discrete-time systems. 
Numerical studies in the literature report nonconvergent behavior such as limit cycles, but a general analytical treatment is still missing.
It is not even known whether learning preserves closed-loop stability, without which the \gls{pg} dynamics are undefined.
To address these gaps, we study a class of preconditioned \gls{pg} dynamics that contains the vanilla, natural, and quasi-Newton variants. In this class, preconditioners and learning rates define the metric in which the players follow their gradients.
Unlike in the single-player case, this metric can change the qualitative behavior of learning, whereas every behavior we identify occurs in both time domains.
Deriving the game Hessian in closed form, we prove that local convergence to a hyperbolic \gls{fne} is independent of the metric if the game is locally monotone or potential-like, give a sufficient condition for general games that reveals the role of the metric and a bias toward convergence, and confirm numerically that limit cycles can emerge from Hopf bifurcations of \glspl{fne}.
For closed-loop stability, the metric is even decisive:
we give a sufficient condition for a finite-time loss of closed-loop stability, which vanilla \gls{pg} meets in examples, and prove that natural and quasi-Newton \gls{pg} never lose closed-loop stability at a finite gain in any game. 
\end{abstract}

\glsresetall
\section{Introduction}
\label{sec:introduction}

\IEEEPARstart{D}{ynamic} games provide a formal framework for modeling interactions among multiple players, each optimizing an individual objective that depends on a shared dynamical system and the collective behavior of all players~\cite{bacsar1998dynamic}.
Applications range from autonomous driving~\cite{hang_human-like_2021, li_game_2018} and energy systems~\cite{coogan_energy_2013, pilz_dynamic_2020} to human--machine systems~\cite{li2019differential, varga_toward_2024}. 
\Gls{lq} games, the multi-player extension of the celebrated \gls{lq} regulator, play a central role in dynamic game theory~\cite{engwerda2005lq}.
The majority of the literature on \gls{lq} games focuses on characterizing and computing \glspl{fne}~\cite{engwerda2005lq, possieri_algebraic_2015, nortmann_nash_2024, handwerker_coupled-improvement_2026}. 
Predicting behavior by an \gls{fne} presupposes that the players adopt it. Computing it, however, requires all players' costs, whereas in many applications each player knows only its own~\cite{gunther_infinite-horizon_2026, gunther2025inverse}, so equilibrium behavior can only emerge, or fail to emerge, through learning~\cite{fudenberg1998theory}.
\Gls{pg} is a natural and widely used choice for this learning, since each player only needs the gradient of its own cost~\cite{mazumdar_gradient-based_2020}, and underlies many empirical successes in multi-agent learning~\cite{jaderberg2019human,vinyals2019grandmaster,bansal2018emergent}. Just as the \gls{lq} regulator serves as a benchmark for single-agent \gls{pg}~\cite{fazel2018global}, \gls{lq} games provide a setting in which multi-agent \gls{pg} can be analyzed exactly. %

For the \gls{lq} regulator with a \gls{ct} or \gls{dt} system, \gls{pg} converges globally despite nonconvexity~\cite{fazel2018global,bu_policy_2020}, preserves closed-loop stability because the cost decreases along the gradient flow and diverges at the boundary of the set of stabilizing gains, and its variants, e.g., \textit{vanilla}, \textit{natural}, and \textit{quasi-Newton} \gls{pg}, differ consequently only in their convergence rates~\cite{fazel2018global,bu_policy_2020}. %

In a game setting, each player still descends its own cost, but this cost also depends on the policies of the other players.
As they learn at the same time, the cost landscape of each player moves, and none of these properties can be taken for granted.
Optimality is replaced by equilibrium concepts like the \gls{fne}, whose existence and uniqueness are not guaranteed~\cite{engwerda2005lq}.
The \gls{pg} dynamics form a coupled nonlinear system rather than a gradient flow of a single cost, so classical convergence arguments do not apply~\cite{mazumdar_gradient-based_2020}.
A player's cost can also increase as the policies of the others change, so the argument by which \gls{pg} preserves closed-loop stability for a single player no longer applies.
With neither convergence nor closed-loop stability guaranteed, each may hold for one variant and fail for another.

In the related setting of \textit{continuous games}, where each player chooses its action from a continuous set and the costs are differentiable functions of all actions without dynamic constraints, such coupled gradient dynamics are well studied.
Their analysis rests on the \textit{pseudogradient}, which stacks the gradients of all players, and its Jacobian, the so-called \textit{game Hessian}~\cite{rosen1965existence,balduzzi2018mechanics}.
In games with a potential cost structure, the antisymmetric part of the game Hessian vanishes and the gradient dynamics descend a single potential, whereas in other games this part induces rotation that can make them cycle~\cite{balduzzi2018mechanics}. %
Beyond potential games, global results mostly rest on strict monotonicity of the pseudogradient, which ensures a unique equilibrium and global convergence of the gradient dynamics~\cite{rosen1965existence}, and equilibrium seeking in control typically assumes such monotonicity~\cite{belgioioso_distributed_2022} or, at the level of the game Hessian, diagonal dominance~\cite{frihauf_nash_2012}. %
Local analyses near an equilibrium need no such assumptions and rest on the game Hessian. It identifies differential Nash equilibria~\cite{ratliff2016characterization} and reveals that gradient-based learning can, in general, avoid Nash equilibria and converge to non-Nash points~\cite{mazumdar_gradient-based_2020}.

These tools apply to \gls{lq} games in principle but require the game Hessian, which has not been available so far and has been considered difficult to derive, since the costs are given only implicitly through dynamic constraints~\cite[Sec.~5]{mazumdar_policy-gradient_2020}.
Convergence of \gls{pg} in \gls{lq} games is known only under restrictive structure, including infinite-horizon zero-sum games~\cite{zhang2019policy} and finite-horizon general-sum games with additive noise~\cite{hambly2023policy,shibl2026scalable}. %
For infinite-horizon general-sum games, numerical studies reveal saddle-induced divergence and limit cycles for systems in both \gls{ct}~\cite{Thommes2026} and \gls{dt}~\cite{mazumdar_policy-gradient_2020,li2025multi}, so global convergence cannot be expected in general.
In scalar two-player games, convergence has been established in \gls{dt} if each player penalizes only its own input~\cite{salizzoni2025convergence}, whereas in \gls{ct}, \gls{pg} can diverge if each cost also penalizes the input of the other player~\cite{Thommes2026}.
What remains open is an analytical understanding of \gls{pg} dynamics near \glspl{fne} in the general case, in particular of how local convergence is shaped and how limit cycles relate to the \glspl{fne}.

Moreover, unlike in continuous games, the costs of an \gls{lq} game are defined only on the set of stabilizing gains, which raises the question whether \gls{pg} can lose closed-loop stability during learning.
Such a loss ends learning and can have irreversible consequences wherever the intermediate policies act on the controlled system.
Existing guarantees rest on mechanisms, such as projection~\cite{zhang2019policy} or robustly stabilizing initializations~\cite{zhang_stability_2020} in zero-sum games, or, in general-sum games, on requirements of actor--critic schemes, such as tuning laws that use the costs of the other players~\cite{vamvoudakis2011multi} or time-scale separation and conditions on the costs of all players~\cite{vamvoudakis_non-zero_2015}.
For \gls{pg} without such mechanisms or requirements, it is not known whether closed-loop stability is preserved in general-sum \gls{lq} games.

The literature on these questions predominantly treats \gls{dt} games with vanilla \gls{pg}~\cite{mazumdar_policy-gradient_2020,li2025multi,salizzoni2025convergence}, whereas \gls{ct} games and other gradient variants have been studied mainly numerically~\cite{Thommes2026,guan2024policy} or only for zero-sum or finite-horizon games~\cite{zhang2019policy,zhang_stability_2020,hambly2023policy,shibl2026scalable}. %
Yet the time domain changes the structure of the game, since the conditions for an \gls{fne} are coupled Riccati equations in \gls{ct} but not of Riccati type in \gls{dt}~\cite[Rem.~3.4]{monti_feedback_2024}.
Whether the time domain of the system and the gradient variant affect only convergence rates, as for a single player, or change the qualitative behavior is unknown.

\textit{Contributions:}
To address these gaps, we develop a unified analysis of preconditioned \gls{pg} dynamics, in which each player follows its gradient in a metric of its own, including vanilla, natural, and quasi-Newton \gls{pg}, in infinite-horizon general-sum \gls{lq} games with a \gls{ct} or \gls{dt} system.
Our main result is that, unlike for a single player, the metric can decide whether \gls{pg} converges locally to an \gls{fne} and whether it preserves closed-loop stability, whereas the time domain does not change which behaviors can occur.
Specifically, we make the following contributions:
\begin{itemize}
    \item We derive the game Hessian in closed form and prove that, for every metric, the stationary points are exactly the \glspl{fne} (Section~\ref{sec:derivatives}).
    \item We prove that local convergence to a hyperbolic \gls{fne} is independent of the metric if the game is locally monotone or potential-like, give a sufficient condition for general games that reveals the role of the metric and a bias toward convergence, and show numerically that limit cycles can emerge from Hopf bifurcations of \glspl{fne} (Section~\ref{sec:local}).
    \item We give a sufficient condition for a finite-time loss of closed-loop stability, which vanilla \gls{pg} meets in examples, and prove that natural and quasi-Newton \gls{pg} never lose closed-loop stability at a finite gain (Section~\ref{sec:stability}).
\end{itemize}

\textit{Notation:}
The norm $\|\cdot\|$ is the Euclidean norm of vectors and the spectral norm of matrices.
For a matrix $Y$, $\sigma(Y)$ is its spectrum, and $\operatorname{cond}(Y):=\|Y\|\|Y^{-1}\|$ its condition number.
For Hermitian matrices, $\lambda_{\min}$, $\lambda_{\max}$ denote the extreme eigenvalues, and $\succ$ ($\succeq$) positive (semi)definiteness.
Further, $\otimes$ is the Kronecker product, $\vect$ stacks the columns of a matrix, $\mathrm{col}(\cdot)$ denotes vertical concatenation, $\operatorname{diag}(\cdot)$ a block-diagonal matrix, and $\delta_{ij}$ the Kronecker delta.
$\mathbb C_-$ is the open left half-plane, and $\Cs$ is the open left half-plane in \gls{ct} and the open unit disc in \gls{dt}.
For a set $\mathcal S$, $\partial\mathcal S$ and $\overline{\mathcal S}$ are its boundary and closure, and $C^1(\mathcal S)$ are the continuously differentiable real functions on $\mathcal S$.
Finally, $O(s)$ denotes a quantity whose norm is at most $cs$ for some $c>0$.

\section{Problem Setting}
\label{sec:problem_formulation}

We consider an $N$-player general-sum infinite-horizon \gls{lq} game in both \gls{ct} and \gls{dt}.
The linear system dynamics are given by
\begin{equation}
    \begin{cases}
        \displaystyle 
    \dot{x}(\tau) = A x(\tau) + \sum_{i=1}^N B_i u_i(\tau), & \text{(CT)},\\[4pt]
        \displaystyle 
    x(\tau+1) = A x(\tau) + \sum_{i=1}^N B_i u_i(\tau), & \text{(DT)},
    \end{cases}
    \label{eq:dynamics}
\end{equation}
with \(x(0)\sim\mathcal{D}_0\), where $x(\tau) \in \mathbb{R}^n$ denotes the state and $u_i(\tau) \in \mathbb{R}^{m_i}$ the control input of player $i \in \mathcal{N} := \{1,\dots,N\}$, $A \in \mathbb{R}^{n \times n}$ the system matrix, $B_i \in \mathbb{R}^{n \times m_i}$ the input matrix of player $i\in\mathcal{N}$, and $\mathcal{D}_0$ an initial state distribution with finite second moment $\Sigma_0:=\mathbb E[x(0)x(0)^\top] \succ 0$.
\begin{assumption} \label{ass:system}
    The system is jointly stabilizable by all players, i.e., $(A,[B_1,\dots,B_N])$ is stabilizable.
\end{assumption}

We restrict our attention to linear state-feedback policies
\begin{equation}
    u_i(\tau) = -K_i \, x(\tau) \qquad \forall \, i \in \mathcal{N},
    \label{eq:policies}
\end{equation}
where $K_i\in\mathbb{R}^{m_i\times n}$ and denote $K := \mathrm{col}\!\left(\vect (K_i)\right)_{i=1}^N \in \mathbb{R}^d$, where $d := \sum_{i=1}^N m_i n$. 
The resulting closed-loop matrix is
\begin{equation}
    F(K) := A - \sum_{i=1}^N B_i K_i .
    \label{eq:closed_loop}
\end{equation}
We refer to the feedback gains of all players except $i$ as $K_{\neg i}$.
For brevity, we omit explicit dependence on $K$ whenever unambiguous.
We denote by $\mathcal{K} \subseteq \mathbb{R}^d$ the set of stabilizing feedback gains, i.e., of all $K$ for which $F(K)$ is Hurwitz (\gls{ct}) resp.\ Schur (\gls{dt}), so that $\sigma(F(K))\subset\Cs$. This set is open and generally unbounded \cite{bu2019topological}, and it is nonempty by Assumption~\ref{ass:system}.

Each player $i \in \mathcal{N}$ seeks to minimize its individual infinite-horizon quadratic cost $J_i : \mathcal{K}\to\mathbb{R}$
\begin{equation}
\label{eq:cost}
J_i(K) =  
\begin{cases}
\displaystyle 
\mathbb{E}
\bigg[
\int_0^{\infty} 
\big( x^\top Q_i x + \sum_{j=1}^N u_j^\top R_{ij} u_j \big) d\tau
\bigg], & \text{(CT)},\\[12pt]
\displaystyle
\mathbb{E}
\bigg[ 
\sum_{\tau=0}^{\infty} 
\big( x^\top Q_i x + \sum_{j=1}^N u_j^\top R_{ij} u_j \big)
\bigg], & \text{(DT)},
\end{cases}
\end{equation}
where the expectation is taken over $x(0)\sim\mathcal D_0$, and $Q_i \in \mathbb{R}^{n \times n}$ and $R_{ij} \in \mathbb{R}^{m_j \times m_j}$, for all $i, j \in \mathcal{N}$, are the symmetric state and control weighting matrices, respectively.

\begin{assumption}
\label{ass:cost}
The state and control weighting matrices satisfy $Q_i \succ 0, R_{ii} \succ 0$, and $R_{ij} \succeq 0$ for all $i,j\in\mathcal{N}, j\neq i$.
\end{assumption}

\begin{remark}
Sections~\ref{sec:derivatives} and~\ref{sec:local} remain valid for $Q_i\succeq0$, whereas Section~\ref{sec:stability} needs $Q_i\succ0$.
For a single player, $Q\succeq0$ with $(A,Q^{1/2})$ observable suffices.
In a game, the gains of the other players move the eigenvectors of $A-\sum_{j\neq i} B_j K_j$, the system seen by player~$i$, possibly into directions that it does not weight, even if $(A,Q_i^{1/2})$ is observable.
With $Q_i\succ0$,  every player who can drive a mode toward instability has an interest in preventing this, whatever the gains of the other players.
\end{remark}

For $K \in \mathcal{K}$, let $M_i(K) := Q_i + \sum_{j=1}^N K_j^\top R_{ij} K_j$ be the effective cost matrix of player $i$ under linear feedback gains, and let $P_i(K)\in\mathbb{R}^{n\times n}$ and $X(K)\in\mathbb{R}^{n\times n}$ denote the unique solutions of the Lyapunov equations
\begin{align}
P_i(K)&: \begin{cases}
    0 = F(K)^\top P_i + P_i F(K) + M_i(K), & \text{(CT)}, \\
    P_i = F(K)^\top P_i F(K) + M_i(K) , & \text{(DT)},
\end{cases}
\label{eq:PM_lyap}\\
X(K)&: \begin{cases}
    0 = F(K) X + X F(K)^\top + \Sigma_0, & \text{(CT)}, \\
    X = F(K) X F(K)^\top + \Sigma_0, & \text{(DT)}.
\end{cases} \label{eq:X_lyap}
\end{align}
Then $P_i(K)\succ0$ and $X(K)\succ0$ for all $K\in\mathcal{K}$ by Assumption~\ref{ass:cost} and $\Sigma_0\succ0$. The matrix $X(K)=\mathbb E[\int_0^\infty x(\tau)x(\tau)^\top d\tau]$ resp.\ $\mathbb E[\sum_{\tau\ge0}x(\tau)x(\tau)^\top]$ is the \emph{state correlation matrix} accumulated along the closed-loop trajectories.
With~\eqref{eq:PM_lyap}, the cost in~\eqref{eq:cost} admits the compact representation
\begin{equation} \label{eq:closed_form_cost}
J_i(K) = \tr(P_i(K) \Sigma_0).
\end{equation}

\begin{definition}[Feedback Nash equilibrium] \label{def:FNE}
A tuple $K^\star \in \mathcal{K}$ is an \gls{fne} if, for every player $i \in \mathcal{N}$,
\begin{equation}
    J_i(K_i^\star, K_{\neg i}^\star)
    \le
    J_i(K_i, K_{\neg i}^\star)
    \qquad \forall K_i \in \mathcal{K}_i(K_{\neg i}^\star),
    \label{eq:nash_def}
\end{equation}
where $\mathcal{K}_i(K_{\neg i}^\star) := \{K_i \mid (K_i, K_{\neg i}^\star) \in \mathcal{K}\}$ denotes the open set of stabilizing feedback gains of player~$i$ given $K_{\neg i}^\star$.
\end{definition}

Infinite-horizon \gls{lq} games may admit zero, finitely many, or infinitely many \glspl{fne} \cite{engwerda2005lq}. 
We denote by $\mathcal{K}^{\mathrm{FNE}} \subseteq \mathcal{K}$ the set of all \glspl{fne}.

The focus of this work is on \gls{pg} dynamics, where each player adjusts its feedback gain based on the gradient of its own cost.
We study the continuous-time limit of vanishing step sizes, which isolates the effects of the multi-player interaction from those of finite step sizes.
Specifically, player $i$ adapts its policy according to
\begin{equation}
    \dot{K}_i
    =
    - \gamma_i \, C_i^u(K) \, \nabla_{K_i} J_i\big(K\big) \, C_i^x(K) ,
    \label{eq:adaptation}
\end{equation}
where $\gamma_i >0$ denotes the learning rate.
The matrices $C_i^u(K) \in \mathbb{R}^{m_i \times m_i}$ and $C_i^x(K) \in \mathbb{R}^{n \times n}$ are continuously differentiable in $K$ and satisfy
$C_i^u(K) \succ 0$ and $C_i^x(K) \succ 0$ for all $K \in \mathcal{K}$.
They act as preconditioners on the control and state dimensions, respectively.
Equivalently, player~$i$ follows the negative gradient of $J_i$ in the metric $(\gamma_iC_i^x\otimes C_i^u)^{-1}$ on its gains, so its learning rate and preconditioners set the geometry in which it learns.
With the pseudogradient $\omega : \mathcal{K}\to \mathbb{R}^d$,
\begin{equation} \label{eq:def_omega}
    \omega(K) := \mathrm{col}\big(\vect(\nabla_{K_i} J_i(K))\big)_{i=1}^N,
\end{equation}
the combined \gls{pg} dynamics read
\begin{equation}\label{eq:gradient_dynamics}
    \dot{K} = -\Gamma \, C(K) \, \omega(K),
\end{equation}
with $\Gamma := \operatorname{diag}\big(\gamma_i I_{m_i n}\big)_{i=1}^N \succ 0$ and $C(K) := \operatorname{diag}\big(C_i^{x}(K) \otimes C_i^u(K)\big)_{i=1}^N \succ 0$. The matrix $(\Gamma C(K))^{-1}$ collects the metrics of all players, and we call it the metric of the \gls{pg} dynamics~\eqref{eq:gradient_dynamics}.
Since $\omega$ is analytic on $\mathcal K$ (Lemma~\ref{lem:lyapunov_derivative} and Proposition~\ref{prop:gradient}) and the preconditioners are continuously differentiable, the vector field is continuously differentiable and thus locally Lipschitz on the open set $\mathcal K$, so~\eqref{eq:gradient_dynamics} has a unique maximal solution $K:[0,t_{\max})\to\mathcal K$ for every $K(0)\in\mathcal K$~\cite[Sec.~3.1]{khalil_nonlinear_2013}.
Since $\Gamma C(K)\succ0$, the stationary points of~\eqref{eq:gradient_dynamics} are the zeros of $\omega$ for every choice of the preconditioners. We denote them by
\begin{equation}\label{eq:stationary_set}
    \mathcal K^{\mathrm{stat}}:=\{K\in\mathcal K:\omega(K)=0\}.
\end{equation}

The three standard variants of \gls{pg} studied in the literature~\cite{fazel2018global,bu_policy_2020,Thommes2026} are special cases of~\eqref{eq:gradient_dynamics}. %

\begin{definition}[\gls{pg} variants]\label{def:variants}
The dynamics~\eqref{eq:gradient_dynamics} with the preconditioners
\begin{itemize}
\item $C_i^u=I_{m_i}$ and $C_i^x=I_n$ are called \emph{vanilla} \gls{pg},
\item $C_i^u=I_{m_i}$ and $C_i^x=X^{-1}$ are called \emph{natural} \gls{pg},
\item $C_i^u=\frac{1}{2}R_{ii}^{-1}$ (\gls{ct}) resp.\ $C_i^u=\frac{1}{2}(R_{ii}+B_i^\top P_iB_i)^{-1}$ (\gls{dt}) and $C_i^x=X^{-1}$ are called \emph{quasi-Newton} \gls{pg}.
\end{itemize}
\end{definition}

The preconditioners of all variants of Definition~\ref{def:variants} are positive definite and analytic, hence continuously differentiable, on $\mathcal K$. 
Throughout, \gls{ct} and \gls{dt} refer to the system~\eqref{eq:dynamics}. In both cases, the \gls{pg} dynamics~\eqref{eq:gradient_dynamics} evolve in continuous time~$t$.
\section{Differential Structure of the Game}
\label{sec:derivatives}

This section derives the gradient and the game Hessian in closed form, on which the analysis of Sections~\ref{sec:local} and~\ref{sec:stability} rests, and characterizes the stationary points of the \gls{pg} dynamics.
The gradient (Proposition~\ref{prop:gradient}) follows from the derivatives of the Lyapunov solutions (Lemma~\ref{lem:lyapunov_derivative}) by the chain rule, and with it we show that, for every metric, the stationary points are exactly the \glspl{fne} (Theorem~\ref{thm:nash_stationarity}).
Differentiating once more gives the game Hessian (Proposition~\ref{prop:Hessian}), which simplifies at \glspl{fne} (Corollary~\ref{cor:Hessian}).

For the closed-loop matrix~\eqref{eq:closed_loop}, we define the vectorized Lyapunov operator,
\begin{equation}
    F_\oplus(K) := \begin{cases}
        I_n \otimes F + F \otimes I_n , & \text{(CT)}, \\
        F \otimes F - I_{n^2} , & \text{(DT)},
    \end{cases}
\end{equation}
whose inverse exists for all $K \in \mathcal{K}$~\cite[Sec.~2.5]{zhou_robust_1996}. Let $T_{m,n}$ denote the transposition matrix, $T_{m,n}\vect(Y)=\vect(Y^\top)$ for $Y\in\mathbb{R}^{m\times n}$, and define the Lyapunov resolvent %
\begin{equation}
    \tilde F_\oplus^{-1}(K) := F_{\oplus}^{-1}(K) (T_{n,n} + I_{n^2}).
\end{equation}

The derivatives are expressed through the error matrix
\begin{equation}
    E_{ij}(K) :=
    \begin{cases}
        R_{ij} K_j - B_j^\top P_i, & \text{(CT)}, \\
        R_{ij} K_j - B_j^\top P_i F, & \text{(DT)},
    \end{cases}
    \label{eq:def_error}
\end{equation}
which is the first-order optimality residual of player~$j$ from player~$i$'s perspective. For $j=i$, $E_{ii}=0$ is the first-order optimality condition of the \gls{lq} regulator for player~$i$ with the other gains fixed.

\begin{lemma}[Lyapunov derivative] \label{lem:lyapunov_derivative}
    For $K\in\mathcal{K}$ and $i,j\in\mathcal N$, the vectorized partial derivatives of $P_i(K)$ and $X(K)$ with respect to $K_j$ are
    \begin{align}
        \frac{\partial \vect(P_i)}{\partial \vect(K_j)} ={}& - \tilde F_\oplus^{-\top} (I_n \otimes E_{ij}^\top), \label{eq:lyapunov_derivative}\\
        \frac{\partial \vect(X)}{\partial \vect(K_j)} ={}&
        \begin{cases}
            \tilde F_\oplus^{-1} (X \otimes B_j), & \text{(CT)}, \\
            \tilde F_\oplus^{-1} (F X \otimes B_j), & \text{(DT)}.
        \end{cases} \label{eq:X_derivative}
    \end{align}
\end{lemma}

\begin{proof}
    We apply the implicit function theorem to the Lyapunov residuals $L_P(P,K):=F^\top P+PF+M_i$ (\gls{ct}) resp.\ $F^\top PF+M_i-P$ (\gls{dt}) and $L_X(X,K):=FX+XF^\top+\Sigma_0$ (\gls{ct}) resp.\ $FXF^\top+\Sigma_0-X$ (\gls{dt}), with $F=F(K)$ and $M_i=M_i(K)$, which vanish at $P=P_i(K)$ resp.\ $X=X(K)$ for every $K\in\mathcal K$.
    Their Jacobians with respect to the first argument, $\partial\vect(L_P)/\partial\vect(P)=F_\oplus^\top$ and $\partial\vect(L_X)/\partial\vect(X)=F_\oplus$, are invertible on $\mathcal K$.
    Hence $P_i$ and $X$ are analytic on $\mathcal K$, with
    \begin{equation}
    \begin{aligned}
    \frac{\partial\vect(P_i)}{\partial\vect(K_j)}&=-F_\oplus^{-\top}\frac{\partial\vect(L_P)}{\partial\vect(K_j)},\\
    \frac{\partial\vect(X)}{\partial\vect(K_j)}&=-F_\oplus^{-1}\frac{\partial\vect(L_X)}{\partial\vect(K_j)},
    \end{aligned}
    \end{equation}
    where the derivatives of the residuals with respect to $K_j$ are taken for fixed $P$ resp.\ $X$ and evaluated at $P=P_i(K)$ resp.\ $X=X(K)$.
    They are given in the Appendix, and inserting them yields~\eqref{eq:lyapunov_derivative} and~\eqref{eq:X_derivative}.
\end{proof}

\begin{proposition}[Closed-form policy gradient]\label{prop:gradient}
    For $K \in \mathcal{K}$, let $X(K)$ denote the solution of the Lyapunov equation~\eqref{eq:X_lyap} and let $E_{ii}(K)$ be given by~\eqref{eq:def_error} for $j=i$.
    Then the gradient of player $i$'s cost~\eqref{eq:closed_form_cost} with respect to its gain $K_i$ admits the closed-form expression
    \begin{equation} \label{eq:gradient}
        \nabla_{K_i}J_i(K) = 2 E_{ii} X.
    \end{equation}
\end{proposition}

\begin{proof}
    By~\eqref{eq:closed_form_cost}, $J_i=\vect(\Sigma_0)^\top\vect(P_i)$, so the chain rule and Lemma~\ref{lem:lyapunov_derivative} with $j=i$ give $\vect(\nabla_{K_i}J_i)=-(I_n\otimes E_{ii})\tilde F_\oplus^{-1}\vect(\Sigma_0)$.
    Since $T_{n,n}\vect(\Sigma_0)=\vect(\Sigma_0)$ and the vectorized~\eqref{eq:X_lyap} reads $F_\oplus\vect(X)=-\vect(\Sigma_0)$ in \gls{ct} and \gls{dt}, $\tilde F_\oplus^{-1}\vect(\Sigma_0)=-2\vect(X)$, and~\eqref{eq:gradient} follows.
\end{proof}
For \gls{ct} games, \eqref{eq:gradient} was derived in~\cite[Prop.~1]{Thommes2026} by a Lagrangian argument.
Since $X\succ0$, \eqref{eq:gradient} shows that $\omega(K)=0$ if and only if $E_{ii}(K)=0$ for all $i\in\mathcal N$.

For \gls{dt} games with vanilla \gls{pg}, the stationary points~\eqref{eq:stationary_set} are known to coincide with the \glspl{fne}~\cite[Thm.~3.2]{mazumdar_policy-gradient_2020}, and for preconditioned \gls{pg} in \gls{ct} games this was shown in~\cite{Thommes2026}. The following theorem states the equivalence for \gls{ct} and \gls{dt} games and every preconditioner.

\begin{theorem}[Nash--stationarity equivalence]\label{thm:nash_stationarity}
    A point $K^\star \in \mathcal{K}$ is an \gls{fne} (Definition~\ref{def:FNE}) if and only if it is a stationary point of the \gls{pg} dynamics~\eqref{eq:gradient_dynamics}, i.e., $\mathcal{K}^\mathrm{stat} = \mathcal{K}^{\mathrm{FNE}}$.
\end{theorem}

\begin{proof}
    Let $K^\star$ be an \gls{fne}. For every $i\in\mathcal N$, $K_i^\star$ minimizes $J_i(\cdot,K_{\neg i}^\star)$ over the open set $\mathcal K_i(K_{\neg i}^\star)$, so $\nabla_{K_i}J_i(K^\star)=0$. Hence $\omega(K^\star)=0$, i.e., $\mathcal{K}^{\mathrm{FNE}} \subseteq \mathcal{K}^{\mathrm{stat}}$.
    
    Conversely, let $K^\star$ be a stationary point $\omega(K^\star)=0$ and fix $i\in\mathcal N$, so that $E_{ii}(K^\star)=0$.
    For $K_i\in\mathcal K_i(K_{\neg i}^\star)$, let $\Delta K_i:=K_i-K_i^\star$, let $F$ and $P_i$ be evaluated at $(K_i,K_{\neg i}^\star)$, let $F^\star$ and $P^\star_i$ be evaluated at $K^\star$, and let $\Delta P_i =P_i - P_i^\star$.
    We write the Lyapunov equation~\eqref{eq:PM_lyap} of $P_i^\star$ with $F^\star=F+B_i\Delta K_i$, and that of $P_i$ with $M_i(K_i,K_{\neg i}^\star)=M_i(K^\star)+\Delta K_i^\top R_{ii}K_i^\star+K_i^{\star\top}R_{ii}\Delta K_i+\Delta K_i^\top R_{ii}\Delta K_i$. In \gls{dt}, we also use $B_i^\top P_i^\star F=B_i^\top P_i^\star F^\star-B_i^\top P_i^\star B_i\Delta K_i$.
    In the difference, the terms linear in $\Delta K_i$ combine to $\Delta K_i^\top E_{ii}(K^\star)+E_{ii}(K^\star)^\top\Delta K_i=0$, and
    \begin{equation}
    \begin{cases}
    0 = F^\top\Delta P_i+\Delta P_iF+\Delta K_i^\top R_{ii}\Delta K_i, 
    & \text{(CT)},\\
    \Delta P_i=F^\top\Delta P_i F +\Delta K_i^\top(R_{ii}+B_i^\top P_i^\star B_i)\Delta K_i,
    & \text{(DT)}.
    \end{cases}
    \end{equation}
    Since $F$ is Hurwitz resp.\ Schur and the inhomogeneous terms are positive semidefinite (in \gls{dt} because $P_i^\star\succeq0$), the solution satisfies $\Delta P_i\succeq0$.
    Hence $J_i(K_i,K_{\neg i}^\star)-J_i(K^\star)=\tr\left(\Delta P_i\Sigma_0\right)\ge0$ for all $K_i\in\mathcal K_i(K_{\neg i}^\star)$, i.e., $K_i^\star$ is a minimum.
    As this holds for every $i\in\mathcal N$ simultaneously, $K^\star$ is an \gls{fne}, i.e., $\mathcal{K}^{\mathrm{stat}} \subseteq \mathcal{K}^{\mathrm{FNE}}$.
    Combining both directions, $\mathcal{K}^\mathrm{stat} = \mathcal{K}^{\mathrm{FNE}}$. 
\end{proof}

Hence a solution of~\eqref{eq:gradient_dynamics} that converges to a point of $\mathcal K$ converges to an \gls{fne}, since its limit is a stationary point. %
Differentiating the gradient once more gives the game Hessian. %

\begin{definition}[Game Hessian]
\label{def:game_hessian}
The \emph{game Hessian} $H(K)\in\mathbb{R}^{d\times d}$ is the Jacobian of the pseudogradient~\eqref{eq:def_omega}, i.e., $H(K):=\partial\omega(K)/\partial K$.
It has the blocks $H(K)=[H_{ij}(K)]_{i,j\in\mathcal N}$, where
\begin{equation}\label{eq:def_hessian_block}
    H_{ij}(K)
    :=
    \frac{\partial}{\partial \vect(K_j)}
    \vect(\nabla_{K_i} J_i(K))
    \in \mathbb{R}^{(m_i n)\times(m_j n)} .
\end{equation}
\end{definition}

The diagonal blocks $H_{ii}(K)$ are the classical Hessians of $J_i$ with respect to $K_i$, whereas the off-diagonal blocks $H_{ij}(K)$, $i\neq j$, encode the coupling, i.e., how player~$j$'s gain affects player~$i$'s gradient. Unlike classical Hessians, $H(K)$ is generally nonsymmetric.%

For $i,j,k\in\mathcal N$, let
\begin{equation}
    S_{ijk}(K) := \begin{cases}
        \left( I_n \otimes E_{ij} \right)
        \tilde F_\oplus^{-1}
        \left( X \otimes B_k \right), & \text{(CT)}, \\
        \left( I_n \otimes E_{ij} \right)
        \tilde F_\oplus^{-1}
        \left( F X \otimes B_k \right), & \text{(DT)}.
    \end{cases}
    \label{eq:def_sens}
\end{equation}

\begin{proposition}[Closed-form game Hessian]\label{prop:Hessian}
    For $K \in \mathcal{K}$ and all $i,j\in\mathcal{N}$, the Hessian block~\eqref{eq:def_hessian_block} admits, with $S_{ijk}$ from~\eqref{eq:def_sens}, the closed-form expression
    \begin{equation} \label{eq:hessian}
    \begin{aligned}
        H_{ij}(K) ={}& 2 \left[ S_{iji}^\top + S_{iij} \right] \\
        &+ \begin{cases}
        2 \, X \otimes \delta_{ij} R_{ii}, & \text{(CT)}, \\
        2 \, X \otimes \left( \delta_{ij} R_{ii} + B_i^\top P_i B_j \right), & \text{(DT)}.
        \end{cases}
    \end{aligned}
    \end{equation}
\end{proposition}

\begin{proof}
    The expression follows by differentiating the vectorized gradient~\eqref{eq:gradient} with the product rule and Lemma~\ref{lem:lyapunov_derivative}. The calculation is given in the Appendix.
\end{proof}

\begin{corollary}[Game Hessian at \glspl{fne}] \label{cor:Hessian}
    Let \( K^\star \in \mathcal{K} \) be an \gls{fne}.
    Then the Hessian blocks~\eqref{eq:hessian} simplify to
    \begin{align}\label{eq:simplified_Hii}
        H_{ii}(K^\star) &= 
        \begin{cases}
            2 \, \left( X \otimes R_{ii} \right), & \text{(CT)}, \\[0.2em]
            2 \, \left( X \otimes (R_{ii} + B_i^\top P_i B_i) \right), & \text{(DT)},
        \end{cases} \\
        H_{ij}(K^\star) &= 
        \begin{cases}
            2 \, S_{iji}^\top, & i\neq j, \; \text{(CT)}, \\[0.2em]
            2 \, \big( \left( X \otimes B_i^\top P_i B_j \right) + S_{iji}^\top \big), & i\neq j, \; \text{(DT)},
        \end{cases}
    \end{align}
    where $H_{ii}(K^\star) \succ 0$.
\end{corollary}

\begin{proof}
By Theorem~\ref{thm:nash_stationarity}, $\omega(K^\star)=0$, i.e., $E_{ii}=0$ for all $i \in \mathcal{N}$.
Substituting into~\eqref{eq:hessian} yields the stated simplifications, and positive definiteness follows from $X\succ0$, $R_{ii}\succ0$, and $P_i\succeq0$, since the eigenvalues of a Kronecker product are the products of the eigenvalues of its factors.
\end{proof}

\section{Local Dynamics Near Feedback Nash Equilibria}
\label{sec:local}

This section studies the \gls{pg} dynamics~\eqref{eq:gradient_dynamics} near an \gls{fne}, where the game Hessian of Section~\ref{sec:derivatives}, together with the metric, determines their linearization (Section~\ref{sec:local_linear}, Proposition~\ref{prop:linearization}).
For every metric, this linearization excludes purely repelling \glspl{fne} (Theorem~\ref{thm:exclusion}).
Beyond that, local convergence to an \gls{fne} can depend on the metric. We identify structure of the game under which it does not (Section~\ref{sec:local_game}, Theorem~\ref{thm:symmetric}) and otherwise give a sufficient condition for local convergence with a rate that makes the role of the metric explicit (Section~\ref{sec:local_coupling}, Theorem~\ref{thm:gershgorin}, Corollary~\ref{cor:stab_condition}).
An example finally traces an \gls{fne} through these regimes up to a Hopf bifurcation (Section~\ref{sec:local_hopf}).

\subsection{Linearization at Feedback Nash Equilibria}
\label{sec:local_linear}

By Theorem~\ref{thm:nash_stationarity}, the \glspl{fne} are exactly the stationary points of~\eqref{eq:gradient_dynamics}, so we study local convergence to them through linearization.

\begin{proposition}[Linearization]\label{prop:linearization}
Let $K^\star\in\mathcal K$ be an \gls{fne}. The Jacobian of the \gls{pg} dynamics~\eqref{eq:gradient_dynamics} at $K^\star$ is
\begin{equation} \label{eq:jacobian_critical}
    \mathcal{J}(K^\star)= -\Gamma C(K^\star) \, H (K^\star),
\end{equation}
with the blocks, for all $i,j\in\mathcal N$,
\begin{equation} \label{eq:jacobian_ii}
    \mathcal J_{ij}(K^\star)=-\gamma_i\big(C_i^x(K^\star)\otimes C_i^u(K^\star)\big)H_{ij}(K^\star).
\end{equation}
If $\mathcal J(K^\star)$ is Hurwitz, i.e., $\operatorname{Re}\lambda\le-\alpha$ for all $\lambda\in\sigma(\mathcal J(K^\star))$ and some $\alpha>0$, then $K^\star$ is a locally exponentially stable \gls{fne} of the \gls{pg} dynamics with rate $\nu$ for every $\nu\in(0,\alpha)$. If $\mathcal J(K^\star)$ has an eigenvalue with positive real part, then $K^\star$ is unstable.
\end{proposition}

\begin{proof}
The vector field of the \gls{pg} dynamics is continuously differentiable on $\mathcal K$ (Section~\ref{sec:problem_formulation}) with the Jacobian $-\Gamma\big(C(K)H(K)+\nabla_KC(K)\,\omega(K)\big)$. Since $\omega(K^\star)=0$ by Theorem~\ref{thm:nash_stationarity}, the second term vanishes at $K^\star$, which gives~\eqref{eq:jacobian_critical}, and~\eqref{eq:jacobian_ii} follows since $\Gamma C(K^\star)$ is block diagonal.
For $\nu\in(0,\alpha)$, all eigenvalues of $\mathcal J(K^\star)+\nu I$ have negative real parts, and the Lyapunov argument of the indirect method~\cite[Sec.~4.3]{khalil_nonlinear_2013}, applied with the Lyapunov equation of $\mathcal J(K^\star)+\nu I$, yields local exponential stability of $K^\star$ with rate $\nu$. If $\mathcal J(K^\star)$ has an eigenvalue with positive real part, $K^\star$ is unstable by the same method~\cite[Thm.~4.7]{khalil_nonlinear_2013}.
\end{proof}

With Corollary~\ref{cor:Hessian}, the Jacobian~\eqref{eq:jacobian_critical} is explicitly computable, and the rest of this section relates its spectrum to the structure of the game and the metric.
Its diagonal blocks alone already restrict this spectrum, independently of both.

\begin{theorem}[Exclusion of pure repellers]\label{thm:exclusion}
    Let $K^\star \in \mathcal{K}$ be an \gls{fne}. Then the Jacobian $\mathcal{J}(K^\star)$ possesses at least one eigenvalue with negative real part.
\end{theorem}

\begin{proof}
    By Corollary~\ref{cor:Hessian}, each diagonal block $H_{ii}(K^\star)$ is positive definite.
    Hence, $\mathcal{J}_{ii}(K^\star)$ in~\eqref{eq:jacobian_ii} is the negative of a product of two positive definite matrices and therefore has spectrum strictly in $\mathbb C_-$. Consequently, $\tr (\mathcal{J}(K^\star)) = \sum_{i=1}^N\tr(\mathcal{J}_{ii}(K^\star)) < 0$.
    Since the trace equals the sum of eigenvalues, at least one eigenvalue of $\mathcal{J}(K^\star)$ has a strictly negative real part.
\end{proof}

Hence, every \gls{fne} has a nontrivial local stable manifold~\cite{wiggins2003introduction}, and hyperbolic \glspl{fne} are either locally asymptotically stable or of saddle type. %

\subsection{Local Convergence for Every Metric}
\label{sec:local_game}

Local convergence to an \gls{fne} depends not only on the game, encoded in $H(K^\star)$, but also on the metric $(\Gamma C)^{-1}$, since the positive definite factor $\Gamma C(K^\star)$ in~\eqref{eq:jacobian_critical} can change the signs of the real parts of the eigenvalues of $\mathcal J(K^\star)$ if $H(K^\star)$ is nonsymmetric.
This subsection identifies structure of the game under which the metric cannot change local convergence.
Following~\cite{balduzzi2018mechanics}, we split the game Hessian into a symmetric part, which governs gradient play in potential games, and an antisymmetric part, which lets gradient play rotate around equilibria. %
Weighting the cost of player~$i$ by $g_i>0$ leaves the \glspl{fne} unchanged but multiplies the $i$th block row of $H$ by $g_i$, which can hide this structure. In weighted potential games, for instance, $H$ need not be symmetric, but a weighted version is.
We therefore apply this split to a weighted game Hessian.

\begin{definition}[Locally monotone and potential-like]\label{def:monotone}
A \emph{weighting} is a matrix $G=\operatorname{diag}(g_iI_{m_in})_{i=1}^N$ with $g_i>0$. The weighted game Hessian $GH$ has the symmetric part $(GH)^{\mathrm s}:=\frac12\big(GH+(GH)^\top\big)$ and the antisymmetric part $GH-(GH)^{\mathrm s}$.
The game is \emph{locally monotone} at an \gls{fne} $K^\star$ if $\big(GH(K^\star)\big)^{\mathrm s}\succ0$ for some weighting $G$, and \emph{potential-like} at $K^\star$ if $GH(K^\star)$ is symmetric for some weighting $G$.
\end{definition}

If the game is locally monotone at $K^\star$, the weighted pseudogradient $G\omega$ is strictly monotone on a ball around $K^\star$, since $(GH)^{\mathrm s}\succ0$ there by continuity. Potential-like games are the local counterpart of weighted potential games.

At an \gls{fne}, the diagonal blocks $g_iH_{ii}(K^\star)$ of $GH(K^\star)$ are symmetric by Corollary~\ref{cor:Hessian}, so its antisymmetric part arises only from the coupling between players, encoded in the off-diagonal blocks. How the symmetric and antisymmetric parts enter the eigenvalues of $\mathcal J(K^\star)$ follows from~\eqref{eq:jacobian_critical}. Let $\mathcal J(K^\star)v=\lambda v$ with $v\in\mathbb C^d\setminus\{0\}$, so that $-H(K^\star)v=\lambda\big(\Gamma C(K^\star)\big)^{-1}v$. Since $G$ is a multiple of the identity on each block and $\Gamma C(K^\star)$ is block diagonal, they commute, and $G\big(\Gamma C(K^\star)\big)^{-1}\succ0$. Multiplying from the left by $v^*G$ and taking real parts yields
\begin{equation}\label{eq:real_part}
    \operatorname{Re}\lambda=-\frac{v^*\big(GH(K^\star)\big)^{\mathrm s}v}{v^*G\big(\Gamma C(K^\star)\big)^{-1}v}
\end{equation}
for every weighting $G$. Thus, the real parts of the eigenvalues of $\mathcal J(K^\star)$ are governed by the symmetric part of the weighted game Hessian, evaluated on the eigenvectors. The antisymmetric part, the learning rates, and the preconditioners affect their signs only indirectly by influencing the eigenvectors $v$.

\begin{theorem}[Local convergence determined by the game]\label{thm:symmetric}
Let $K^\star\in\mathcal K$ be an \gls{fne}. For every metric, the following holds.
\begin{enumerate}
    \item[(a)] If the game is locally monotone at $K^\star$, then $\mathcal J(K^\star)$ is Hurwitz and $K^\star$ is a locally exponentially stable \gls{fne} of the \gls{pg} dynamics.
    \item[(b)] If the game is potential-like at $K^\star$, i.e., $GH(K^\star)$ is symmetric for a weighting $G$, then all eigenvalues of $\mathcal J(K^\star)$ are real, and $\mathcal J(K^\star)$ has as many negative, zero, and positive eigenvalues as $GH(K^\star)$ has positive, zero, and negative ones, respectively.
\end{enumerate}
\end{theorem}
 
\begin{proof}
(a) The right-hand side of~\eqref{eq:real_part} is negative for every eigenvector, so $\mathcal J(K^\star)$ is Hurwitz, and Proposition~\ref{prop:linearization} applies. (b) Since $\Gamma C(K^\star)G^{-1}$ is symmetric positive definite, $\mathcal J(K^\star)=-\Gamma C(K^\star)G^{-1}\,GH(K^\star)$ is similar to $-\big(\Gamma C(K^\star)G^{-1}\big)^{1/2}\,GH(K^\star)\,\big(\Gamma C(K^\star)G^{-1}\big)^{1/2}$.
If $GH(K^\star)$ is symmetric, so is this matrix, and the eigenvalues of $\mathcal J(K^\star)$ are real. It is also congruent to $-GH(K^\star)$, so, by Sylvester's law of inertia, it has as many positive, zero, and negative eigenvalues as $-GH(K^\star)$.
\end{proof}

If the game is locally monotone at $K^\star$, the positive definite symmetric part of $GH(K^\star)$ dominates, and the rotation induced by the antisymmetric part cannot prevent local convergence to the \gls{fne}. If it is potential-like, the antisymmetric part vanishes, and the symmetric part decides alone: $K^\star$ attracts nearby trajectories if $GH(K^\star)\succ0$ and is unstable if $GH(K^\star)$ has a negative eigenvalue, for every metric, and the real spectrum excludes oscillatory modes near $K^\star$. Consequently, the metric can change local convergence to a hyperbolic \gls{fne} only if the game is neither locally monotone nor potential-like at $K^\star$.

\begin{remark}[Special classes of games]\label{rem:potential}
In weighted potential games~\cite{monderer1996potential}, a potential $\varphi$ satisfies $\nabla_{K_i}\varphi=g_i\nabla_{K_i}J_i$ for all $i\in\mathcal N$, so $GH(K)=\nabla^2\varphi(K)$ is symmetric on all of $\mathcal K$. By Theorem~\ref{thm:symmetric}(b), an \gls{fne} with nonsingular $\nabla^2\varphi(K^\star)$ then attracts nearby trajectories for every metric if it is a strict local minimum of $\varphi$, and for none otherwise.
Identical-interest games, $g_iJ_i=J$ for all $i\in\mathcal N$, are weighted potential games with $\varphi=J$, whose unique \gls{fne} is the optimal gain of the \gls{lq} regulator problem with cost $J$ and the joint input~\cite{fazel2018global,bu_policy_2020}. Here, $GH(K^\star)=\nabla^2J(K^\star)$ is the Hessian of this problem at its optimum, which is positive definite by Corollary~\ref{cor:Hessian} for $N=1$. The game is thus locally monotone, and the \gls{fne} is locally exponentially stable for every metric, consistent with the single-player case.
In scalar two-player games, the metric never changes local convergence to a hyperbolic \gls{fne}, as already observed for the learning rates in continuous games~\cite[Cor.~1(i)]{chasnov2020stability}. Suitable weights make the off-diagonal part of $GH(K^\star)$ symmetric if $H_{12}(K^\star)$ and $H_{21}(K^\star)$ have equal signs, so that the game is potential-like at $K^\star$, and antisymmetric if they have opposite signs, so that it is locally monotone at $K^\star$ by Corollary~\ref{cor:Hessian}. In particular, the saddle-type \gls{fne} behind the divergence observed in such games~\cite{Thommes2026} repels generic nearby trajectories for every metric.
\end{remark}

\subsection{Local Convergence for a Given Metric}
\label{sec:local_coupling}

Theorem~\ref{thm:symmetric} holds for every metric, but only for games with a suitable sign structure of the coupling between the players. For general games, we instead bound the coupling by its strength while keeping the preconditioner, which makes its role explicit at the cost of a more conservative condition. To this end, we aggregate each block of $\mathcal J(K^\star)$ into a scalar, a classical tool to locate the eigenvalues of block matrices~\cite{feingold1962block}.
We consider metrics for which the diagonal blocks~\eqref{eq:jacobian_ii} are symmetric. This covers the variants of Definition~\ref{def:variants}, whose preconditioners commute with the factors of $H_{ii}(K^\star)$ in~\eqref{eq:simplified_Hii}, and makes these blocks negative definite, as their eigenvalues lie in $\mathbb C_-$ (proof of Theorem~\ref{thm:exclusion}).

\begin{definition}[Aggregated Jacobian]\label{def:aggregated}
Let $K^\star\in\mathcal K$ be an \gls{fne} at which the diagonal blocks $\mathcal J_{ii}(K^\star)$ are symmetric. The \emph{aggregated Jacobian} $\hat{\mathcal J}\in\mathbb R^{N\times N}$ at $K^\star$ has the entries
\begin{equation}\label{eq:aggregated_jacobian}
    \hat{\mathcal J}_{ii}:=\lambda_{\max}\big(\mathcal J_{ii}(K^\star)\big),\qquad
    \hat{\mathcal J}_{ij}:=\big\|\mathcal J_{ij}(K^\star)\big\|,\quad i\neq j.
\end{equation}
\end{definition}

The diagonal entries measure the curvature of each player's own cost in its metric, and the off-diagonal entries the strength of the coupling in these metrics. Unlike entrywise Gershgorin bounds, the aggregation evaluates each block as a whole and so retains the preconditioners, which act within the blocks. However, it discards the sign structure among the blocks exploited by Theorem~\ref{thm:symmetric}.
 
\begin{theorem}[Aggregated-Jacobian condition] \label{thm:gershgorin}
Let $K^\star \in \mathcal{K}$ be an \gls{fne} and $\hat{\mathcal J}$ its aggregated Jacobian (Definition~\ref{def:aggregated}). If $\hat{\mathcal J}$ is Hurwitz, then $\mathcal J(K^\star)$ is Hurwitz, and $K^\star$ is a locally exponentially stable \gls{fne} of the \gls{pg} dynamics with rate $\nu$ for every $\nu\in(0,\alpha)$, where $\alpha:=-\max\{\operatorname{Re}\lambda : \lambda\in\sigma(\hat{\mathcal J})\}>0$.
\end{theorem}

\begin{proof}
By Proposition~\ref{prop:linearization}, it suffices to show that every eigenvalue $\lambda$ of $\mathcal J(K^\star)$ satisfies $\operatorname{Re}\lambda\le-\alpha$, which we do by applying the block Gershgorin theorem to diagonal similarity transformations of $\mathcal J(K^\star)$. Since the off-diagonal entries of $\hat{\mathcal J}$ are nonnegative, $\hat{\mathcal J}-cI$ is a Metzler matrix for every $c\in\mathbb R$, and a Metzler matrix $Y\in\mathbb R^{N\times N}$ is Hurwitz if and only if $Y\beta<0$ for some $\beta\in\mathbb R^N_{>0}$~\cite[Prop.~2]{rantzer2011distributed}. Let $c>-\alpha$. Then $\hat{\mathcal J}-cI$ is Hurwitz, so there is $\beta\in\mathbb R^N_{>0}$ with $(\hat{\mathcal J}-cI)\beta<0$, i.e.,
\begin{equation}\label{eq:scaled_dominance}
    \lambda_{\max}(\mathcal J_{ii})+r_i<c,\qquad r_i:=\sum_{j\neq i}\frac{\beta_j}{\beta_i}\|\mathcal J_{ij}\|\qquad\forall i\in\mathcal N.
\end{equation}
The similarity transformation with $\operatorname{diag}(\beta_iI_{m_in})_{i=1}^N$ preserves the eigenvalues of $\mathcal J(K^\star)$ and the diagonal blocks $\mathcal J_{ii}$, and it scales the off-diagonal blocks to $\frac{\beta_j}{\beta_i}\mathcal J_{ij}$. By the block Gershgorin theorem~\cite[Thm.~2]{feingold1962block}, every eigenvalue of $\mathcal J(K^\star)$ thus lies in at least one of the sets
\begin{equation}
    \mathcal G_i:=\sigma(\mathcal J_{ii})\cup\big\{\lambda\in\mathbb C:\|(\mathcal J_{ii}-\lambda I)^{-1}\|^{-1}\le r_i\big\},\quad i\in\mathcal N .
\end{equation}
Since $\mathcal J_{ii}$ is symmetric, $\|(\mathcal J_{ii}-\lambda I)^{-1}\|^{-1}$ is the distance from $\lambda$ to $\sigma(\mathcal J_{ii})\subset[\lambda_{\min}(\mathcal J_{ii}),\lambda_{\max}(\mathcal J_{ii})]$, so $\mathcal G_i$ consists of the discs of radius $r_i$ around the eigenvalues of $\mathcal J_{ii}$.
Hence every $\lambda\in\mathcal G_i$ satisfies $\operatorname{Re}\lambda\le\lambda_{\max}(\mathcal J_{ii})+r_i<c$ by~\eqref{eq:scaled_dominance}. As $c>-\alpha$ is arbitrary, $\operatorname{Re}\lambda\le-\alpha$.
\end{proof}

For nonsymmetric diagonal blocks of $\mathcal{J}(K^\star)$, the proof carries over if $\lambda_{\max}(\mathcal J_{ii})$ is replaced by the largest eigenvalue of the symmetric part of $\mathcal J_{ii}$, its logarithmic 2-norm, which, however, can be nonnegative although $\sigma(\mathcal J_{ii})\subset\mathbb C_-$.

In Theorem~\ref{thm:gershgorin}, the coupling matters only through cycles among the players, in which each player affects the next and the last affects the first. Without such cycles, e.g., if player~1 affects player~2 but not vice versa, $\hat{\mathcal J}$ is triangular up to a reordering of the players, so its eigenvalues are its negative diagonal entries, and it is Hurwitz however strong the coupling is.
By Theorems~\ref{thm:symmetric} and~\ref{thm:gershgorin}, an \gls{fne} at which $\mathcal J(K^\star)$ is not Hurwitz for a given metric requires both that the game is not locally monotone at $K^\star$ and that $\hat{\mathcal J}$ is not Hurwitz, and thus cycles of coupling that are strong compared with the curvature of the players' own costs.

\begin{figure}[!t]
    \centering
    \includegraphics[width=\columnwidth]{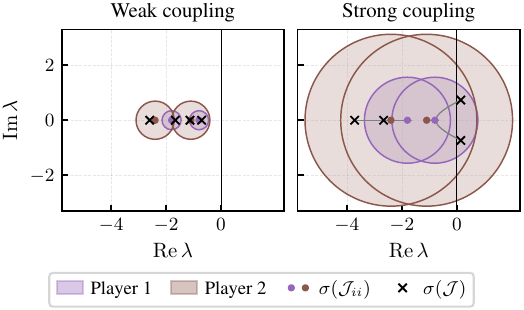}
    \caption{\unboldmath Block Gershgorin sets of a synthetic two-player Jacobian $\mathcal J(K^\star)$. The set of player~$i$ consists of discs around the eigenvalues of $\mathcal J_{ii}$, which lie in $\mathbb C_-$, with radius $\|\mathcal J_{ij}\|$, $j\neq i$, its coupling to the other player. Gray lines trace the eigenvalues of $\mathcal J(K^\star)$ as the coupling grows from zero to its value in the panel. Left: the sets lie in $\mathbb C_-$ and certify that $\mathcal J(K^\star)$ is Hurwitz. Right: a complex pair has crossed the imaginary axis, which requires the sets to cross it as well.}
    \label{fig:gershgorin}
\end{figure}

The block Gershgorin sets in the proof of Theorem~\ref{thm:gershgorin} consist of discs around the eigenvalues of $\mathcal J_{ii}(K^\star)$, which lie in $\mathbb C_-$ and reflect the curvature of the own cost of player~$i$, with a radius given by its coupling to the others (Fig.~\ref{fig:gershgorin}). For the unscaled $\mathcal J(K^\star)$, this radius is $\sum_{j\neq i}\|\mathcal J_{ij}(K^\star)\|$, and the discs lie in $\mathbb C_-$ if and only if the row sums of $\hat{\mathcal J}$ are negative. Theorem~\ref{thm:gershgorin} requires this only after some diagonal rescaling, which removes the conservatism of fixed row or column sums. An eigenvalue with nonnegative real part thus requires the coupling to stretch a disc to the imaginary axis for every such rescaling. Since the discs are centered in $\mathbb C_-$, the curvature of the own costs biases the eigenvalues toward $\mathbb C_-$, consistent with the predominantly convergent behavior of \gls{pg} observed in~\cite{Thommes2026}.

The following corollary bounds the row sums of $\hat{\mathcal J}$, i.e., the discs of the unscaled $\mathcal J(K^\star)$, and thereby shows explicitly how the game parameters and the preconditioners enter Theorem~\ref{thm:gershgorin}.

\begin{corollary}[Explicit local condition]\label{cor:stab_condition}
Let $K^\star \in \mathcal{K}$ be an \gls{fne}.
Assume that, for each $i\in\mathcal N$, $C_i^x(K^\star)$ commutes with $X(K^\star)$ and $C_i^u(K^\star)$ commutes with $R_{ii}$ (\gls{ct}) resp.\ $R_{ii}+B_i^\top P_i(K^\star)B_i$ (\gls{dt}), which holds for the variants of Definition~\ref{def:variants}.
Then the Jacobian $\mathcal J(K^\star)$ is Hurwitz if, for all $i\in\mathcal N$,
\begin{equation} \label{eq:explicit_stability}
\begin{cases}
\begin{aligned}
&\lambda_{\min}(C_i^u R_{ii}) > 2\operatorname{cond}(C_i^x X) \\
&\quad\cdot \| C_i^u B_i^\top \| \|F_\oplus^{-1}\| \sum_{j \neq i} \| E_{ij} \|,
\end{aligned} & \text{(CT)}, \\
\begin{aligned}
&\lambda_{\min}(C_i^u (R_{ii} + B_i^\top P_i B_i)) > \operatorname{cond}(C_i^x X) \\
&\quad\cdot\Big( \sum_{j \neq i} \left\| C_i^u B_i^\top P_i B_j \right\| \\
&\qquad + 2 \| C_i^u B_i^\top \| \| F \| \|F_\oplus^{-1}\| \sum_{j \neq i} \| E_{ij} \| \Big),
\end{aligned}& \text{(DT)}.
\end{cases}
\end{equation}
\end{corollary}

\begin{proof}
By Theorem~\ref{thm:gershgorin}, it suffices that $\hat{\mathcal J}$ is Hurwitz. By the Gershgorin theorem applied to the Metzler matrix $\hat{\mathcal J}$, this holds if all its row sums are negative, i.e., if
\begin{equation}\label{eq:row_sums}
    \lambda_{\max}\big(\mathcal J_{ii}(K^\star)\big)+\sum_{j\neq i}\big\|\mathcal J_{ij}(K^\star)\big\|<0\qquad\forall i\in\mathcal N.
\end{equation}
By~\eqref{eq:jacobian_ii} and~\eqref{eq:simplified_Hii}, $\mathcal J_{ii}(K^\star)=-2\gamma_i(C_i^xX)\otimes(C_i^uR_{ii})$ in \gls{ct}, and the same with $R_{ii}+B_i^\top P_iB_i$ in place of $R_{ii}$ in \gls{dt}. Products of commuting positive definite matrices are symmetric positive definite, and so are Kronecker products of such matrices. Hence, $\mathcal J_{ii}(K^\star)$ is symmetric negative definite, and
$\lambda_{\max}(\mathcal J_{ii}(K^\star))=-2\gamma_i\,\lambda_{\min}(C_i^xX)\,\lambda_{\min}(C_i^uR_{ii})$
in \gls{ct}, and the same with $R_{ii}+B_i^\top P_iB_i$ in place of $R_{ii}$ in \gls{dt}.
For $j\neq i$, Corollary~\ref{cor:Hessian} gives $\mathcal J_{ij}=-2\gamma_i(C_i^xX\otimes C_i^uB_i^\top)\tilde F_\oplus^{-\top}(I_n\otimes E_{ij}^\top)$ in \gls{ct}. With $\|C_i^xX\|=\lambda_{\max}(C_i^xX)$, $\|Y_1\otimes Y_2\|=\|Y_1\|\|Y_2\|$, and $\|T_{n,n}+I_{n^2}\|=2$,
$\|\mathcal J_{ij}\|\le4\gamma_i\,\lambda_{\max}(C_i^xX)\,\|C_i^uB_i^\top\|\,\|F_\oplus^{-1}\|\,\|E_{ij}\|$.
In \gls{dt}, $\mathcal J_{ij}$ contains the additional term $-2\gamma_i\,C_i^xX\otimes C_i^uB_i^\top P_iB_j$, and $X$ is replaced by $XF^\top$ in the first factor, so that
$\|\mathcal J_{ij}\|\le2\gamma_i\,\lambda_{\max}(C_i^xX)\Big(\|C_i^uB_i^\top P_iB_j\| +2\|C_i^uB_i^\top\|\|F\|\|F_\oplus^{-1}\|\|E_{ij}\|\Big)$.
Inserting these bounds into~\eqref{eq:row_sums} and dividing by $2\gamma_i\lambda_{\min}(C_i^xX)$ yields~\eqref{eq:explicit_stability}.
\end{proof}

For each player~$i$, \eqref{eq:explicit_stability} compares the curvature of its own cost with its coupling to the others. In \gls{ct}, the coupling is the product of how unevenly the closed loop excites the state, $\operatorname{cond}(C_i^xX)$, how strongly the input of player~$i$ acts, $\|C_i^uB_i^\top\|$, how slowly the closed loop decays, $\|F_\oplus^{-1}\|$, which blows up as it approaches instability, and how far the gains of the others are from those that player~$i$ would choose for them, $\sum_{j\neq i}\|E_{ij}\|$. In \gls{dt}, a direct term through $P_i$ adds to it.

\begin{remark}[Role of the metric]\label{rem:metric}
For vanilla \gls{pg}, the factor $\operatorname{cond}(C_i^xX)$ in~\eqref{eq:explicit_stability} is $\operatorname{cond}(X)$, which exceeds one unless $X$ is a multiple of the identity. Natural and quasi-Newton \gls{pg} use $C_i^x=X^{-1}$, which reduces the factor to its minimum $\operatorname{cond}(I)=1$ and so minimizes the weight of the inter-player coupling in~\eqref{eq:explicit_stability}.
In Section~\ref{sec:stability}, the same choice preserves closed-loop stability (Theorem~\ref{thm:preservation}).
Quasi-Newton \gls{pg} additionally normalizes the self-curvature: $(C_i^x\otimes C_i^u)H_{ii}(K^\star)=I$ by Corollary~\ref{cor:Hessian}, so that $\mathcal J_{ii}(K^\star)=-\gamma_iI$, and~\eqref{eq:explicit_stability} bounds the coupling terms alone. With unit learning rates, its Euler step of length one is a step of decoupled policy iteration~\cite{handwerker_policy_2026,nortmann_nash_2024}, so quasi-Newton \gls{pg} is a vanishing-step version of this standard scheme for computing \glspl{fne}.
Both effects are consistent with the different convergence rates of the variants observed in~\cite{Thommes2026}.
The learning rates, in contrast, do not affect whether $\hat{\mathcal J}$ is Hurwitz, since $\gamma_i$ scales the $i$th row of $\hat{\mathcal J}$ and positive row scalings preserve the Hurwitz property of a Metzler matrix~\cite[Prop.~2]{rantzer2011distributed}. Hence, Theorems~\ref{thm:symmetric} and~\ref{thm:gershgorin} certify local convergence for all learning rates at once.
\end{remark}

\subsection{Hopf Bifurcations}
\label{sec:local_hopf}

At nonhyperbolic \glspl{fne}, where $\mathcal J(K^\star)$ has eigenvalues on the imaginary axis, the linearization of Section~\ref{sec:local_linear} is inconclusive, and bifurcations can change the qualitative behavior of the \gls{pg} dynamics. In particular, the limit cycles observed in \gls{lq} \gls{pg} dynamics~\cite{mazumdar_policy-gradient_2020, Thommes2026, li2025multi} suggest the presence of Hopf bifurcations~\cite[Sec.~20.2]{wiggins2003introduction}. %

The results above restrict where a Hopf bifurcation of an \gls{fne} can occur, since it requires a purely imaginary eigenvalue pair of $\mathcal J(K^\star)$. This requires $d\ge3$, since $\tr\mathcal J(K^\star)<0$ by the proof of Theorem~\ref{thm:exclusion}. In a scalar two-player setting, $d=2$, so no Hopf bifurcation of an \gls{fne} can occur, which is consistent with the global convergence result of~\cite{salizzoni2025convergence}. Moreover, the game must be neither locally monotone nor potential-like at $K^\star$ (Theorem~\ref{thm:symmetric}), and $\hat{\mathcal J}$ must not be Hurwitz (Theorem~\ref{thm:gershgorin}).

We show that such a bifurcation does occur in the \gls{ct} scalar three-player game
\begin{equation}\label{eq:bifurcation_game}
\begin{array}{@{}rlrlrlrl@{}}
A &= 0, & B_1 &= 1, & B_2 &= 1, & B_3 &= 1,
\\
Q_1 &= 1, & R_{11} &=\theta, & R_{12} &= 20, & R_{13} &= 10,
\\
Q_2 &= 10, & R_{21} &= 0, & R_{22} &= 1, & R_{23} &= 10,
\\
Q_3 &= 10, & R_{31} &= 0, & R_{32} &= 20, & R_{33} &= 1,
\end{array}
\end{equation}
with a parameter $\theta>0$, and in the \gls{dt} game obtained by discretizing the system~\eqref{eq:dynamics} with sample time $h=0.005$, i.e., $A=1$ and $B_i=h$, with the same weights. For $\theta=0.3$, vanilla \gls{pg} shows an attracting limit cycle in the \gls{ct} game~\cite{Thommes2026}.

We follow the \gls{fne} in $\theta$ with a common unit learning rate. Since generic solutions of natural \gls{pg} do not converge to the \gls{fne} once it is not locally asymptotically stable, we compute it as the limit of quasi-Newton \gls{pg}, which converges to it for every $\theta$ in $[0.001,0.5]$ on a grid of step $10^{-3}$ in both games. Along this branch, we track the spectrum of $\mathcal J(K^\star)$ with the closed-form Jacobian~\eqref{eq:jacobian_critical} and confirm the resulting limit cycles by simulation. Since $n=1$, $X(K)$ is a positive scalar, and the natural \gls{pg} field is the vanilla \gls{pg} field divided by $X(K)$. Both variants thus have the same orbits, and their Jacobians at an \gls{fne} differ only by the factor $X(K^\star)$.

\begin{figure}[!t]
    \centering
    \includegraphics[width=\columnwidth]{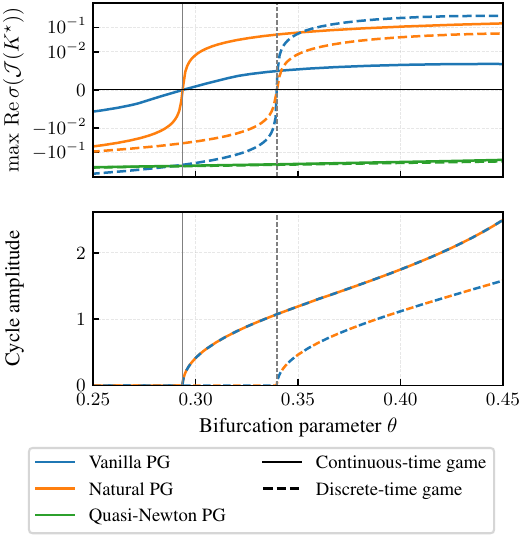}
    \caption{\unboldmath Vanilla, natural, and quasi-Newton \gls{pg} in the game~\eqref{eq:bifurcation_game} in \gls{ct} (solid) and its discretization with $h=0.005$ (dashed). Top: largest real part of the eigenvalues of $\mathcal J(K^\star)$ along the \gls{fne} branch, on a symmetric logarithmic scale. Bottom: amplitude of the limit cycle, which vanilla and natural \gls{pg} share (two-colored curves), whereas quasi-Newton \gls{pg} converges to the \gls{fne}. The amplitude is measured as the semi-minor axis of the cycle, i.e., its smallest distance from the \gls{fne} in the eigenspace of the critical eigenvalue pair of $\mathcal J(K^\star)$. The vertical lines mark the Hopf points $\theta_{\mathrm H}\approx0.294$ resp.\ $0.340$.}
    \label{fig:bifurcation}
\end{figure}

Both games are locally monotone at the \gls{fne} up to $\theta\approx0.18$, so Theorem~\ref{thm:symmetric}(a) certifies local convergence to it for every metric. This is sharp: above this value, sufficiently slowing down player~1 makes the \gls{fne} unstable, so the metric matters from there on. %
With a common learning rate, vanilla and natural \gls{pg} keep the \gls{fne} locally asymptotically stable up to $\theta_{\mathrm H}\approx0.294$ (\gls{ct}) resp.\ $0.340$ (\gls{dt}).
At $\theta_{\mathrm H}$, a complex-conjugate eigenvalue pair, at about $\pm0.76\mathrm i$ for natural \gls{pg} in both games, crosses the imaginary axis transversally, while the remaining eigenvalue stays strictly negative (Fig.~\ref{fig:bifurcation}, top).
Quasi-Newton \gls{pg}, which effectively speeds up player~1 relative to the others, keeps the \gls{fne} locally asymptotically stable on the whole grid, so above $\theta_{\mathrm H}$ the metric decides whether the \gls{fne} attracts nearby trajectories or is of saddle type.
For $\theta$ slightly above $\theta_{\mathrm H}$, simulations show an attracting limit cycle of natural, and thus of vanilla, \gls{pg} around the \gls{fne}, whose amplitude grows like $\sqrt{\theta-\theta_{\mathrm H}}$ (Fig.~\ref{fig:bifurcation}, bottom), as for a supercritical Hopf bifurcation~\cite[Thm.~20.2.3]{wiggins2003introduction}.
The sign condition of this theorem holds: the first Lyapunov coefficient at $\theta_{\mathrm H}$, evaluated with symbolic derivatives of the natural \gls{pg} vector field, is $\ell_1\approx-0.010$ resp.\ $-0.008$.

\section{Closed-Loop Stability Along PG Trajectories}\label{sec:stability}

Convergence to an \gls{fne} (Section~\ref{sec:local}) concerns the limit of learning, but closed-loop stability must hold throughout: if it is lost, the costs~\eqref{eq:cost} and thus the \gls{pg} dynamics~\eqref{eq:gradient_dynamics} become undefined, so learning ends.
If the players learn online, i.e., apply their current gains to the system, the loss also destabilizes the system itself, which can have severe consequences.
Formally, since a solution of~\eqref{eq:gradient_dynamics} exists only while closed-loop stability holds, we ask whether, on its maximal interval $[0,t_{\max})$, the stability margin of $F(K(t))$ can tend to zero while $K(t)$ stays bounded, i.e., whether closed-loop stability can be lost at a finite gain.
Unbounded gains lie outside the scope of this paper.
We say that the solution \emph{escapes} through $\partial\mathcal K$ if $t_{\max}<\infty$ and $K(t)$ converges to a point of $\partial\mathcal K$ as $t\to t_{\max}$.

We show that vanilla \gls{pg} can escape (Corollary~\ref{cor:vanilla}), whereas natural and quasi-Newton \gls{pg} never lose closed-loop stability at a finite gain (Theorem~\ref{thm:preservation}), in \gls{ct} and \gls{dt} games.
Section~\ref{sec:open_domains} provides lemmata on escape through and avoidance of the boundary for general vector fields.
Section~\ref{sec:lyapunov} gives the leading-order form of the Lyapunov solutions $P_i$ and $X$ near the boundary.
With it, Sections~\ref{sec:escape} and~\ref{sec:preservation} prove the underlying results for general preconditioners (Theorems~\ref{thm:escape} and~\ref{thm:preservation}), and Section~\ref{sec:stability_example} illustrates them.

\subsection{Vector Fields on Open Domains}\label{sec:open_domains}

Results on set invariance and barrier functions \cite{blanchini_set_1999, ames_control_2019} require the vector field to be defined on the boundary of the set, which is not the case for~\eqref{eq:gradient_dynamics}, and certify only invariance, whereas we also need to certify escape through the boundary.
We therefore establish two lemmata for general vector fields on open domains, which we later apply to the \gls{pg} dynamics~\eqref{eq:gradient_dynamics}.
Let $\mathcal Z\subseteq\mathbb R^d$ be open, $f:\mathcal Z\to\mathbb R^d$ locally Lipschitz, and $z:[0,t_{\max})\to\mathcal Z$ a maximal solution of $\dot z=f(z)$.

Lemma~\ref{lem:escape} rests on the finite-length argument from Łojasiewicz's convergence proof for gradient flows, see, e.g.,~\cite[proof of Thm.~2.2]{absil_convergence_2005}: if the speed of a solution $z(t)$ is bounded by the rate of decrease of a Lyapunov-like function $\psi$, its path length is bounded by the decrease of $\psi$.

\begin{lemma}[Boundary escape]\label{lem:escape}
Let $z_\partial\in\partial\mathcal Z$, let $\mathcal B:=\mathcal B_r(z_\partial)$ be the open ball of radius $r>0$ around $z_\partial$, and let $\psi\in C^1(\mathcal B\cap\mathcal Z)$, with derivative $\dot\psi$ along $\dot z=f(z)$, and $c_\psi,c_L>0$ be such that, for all $z\in\mathcal B\cap\mathcal Z$,
\begin{equation}\label{eq:escape_cond}
\text{(E1) }\psi(z)>0,\;\text{(E2) }\dot\psi(z)\le-c_\psi,\;\text{(E3) }\|f(z)\|\le-c_L\dot\psi(z).
\end{equation}
Then every solution with $z(0)\in\mathcal B\cap\mathcal Z$ and $\|z(0)-z_\partial\|+c_L\psi(z(0))<r$ escapes through $\partial\mathcal Z$, i.e., converges to a point of $\partial\mathcal Z$ as $t\to t_{\max}$, with $t_{\max}\le \psi(z(0))/c_\psi$.
\end{lemma}

\begin{proof}
We first show that the solution cannot leave $\mathcal B$, and then use the decrease of $\psi$ to bound $t_{\max}$ and the path length.
Let $z_0:=z(0)$, $r_0:=\|z_0-z_\partial\|+c_L\psi(z_0)<r$, and $t_{\mathrm e}:=\sup\{t<t_{\max}:z([0,t])\subset\mathcal B\}$.
For $t<t_{\mathrm e}$, (E3) and (E1) give
\begin{equation}\label{eq:escape_path}
\begin{aligned}
\|z(t)-z_0\|&\le\int_0^t\|f(z(s))\|\,ds\\
&\le c_L\big(\psi(z_0)-\psi(z(t))\big)<c_L\psi(z_0),
\end{aligned}
\end{equation}
hence $\|z(t)-z_\partial\|<r_0$.
If $t_{\mathrm e}<t_{\max}$, continuity would give $\|z(t_{\mathrm e})-z_\partial\|\le r_0<r$, so the solution would stay in $\mathcal B$ beyond $t_{\mathrm e}$, contradicting the definition of $t_{\mathrm e}$.
Thus $z(t)\in\mathcal B\cap\mathcal Z$ on $[0,t_{\max})$.
By (E1) and (E2), $0<\psi(z(t))\le \psi(z_0)-c_\psi t$, hence $t_{\max}\le \psi(z_0)/c_\psi$.
By \eqref{eq:escape_path}, the path length is at most $c_L\psi(z_0)$, so $z(t)$ converges to some $\hat z$ as $t\to t_{\max}$.
If $\hat z\in\mathcal Z$, the solution could be continued beyond $t_{\max}$~\cite[Sec.~3.1]{khalil_nonlinear_2013}, contradicting maximality.
Hence $\hat z\in\partial\mathcal Z$.
\end{proof}

Lemma~\ref{lem:bounded} rests on the classical barrier argument: a function that vanishes on $\partial\mathcal Z$ and does not decrease along solutions near it keeps bounded solutions away from $\partial\mathcal Z$.
For~\eqref{eq:gradient_dynamics}, we know such a function only near each boundary point, the total critical margin at that point (Section~\ref{sec:preservation}), so the lemma combines finitely many functions, whose index will count critical eigenvalues.

\begin{lemma}[Boundary avoidance]\label{lem:bounded}
Let $\psi_1,\dots,\psi_{\bar m}:\overline{\mathcal Z}\to[0,\infty]$ be continuous and positive on $\mathcal Z$, and let every $z_\partial\in\partial\mathcal Z$ satisfy $\psi_m(z_\partial)=0$ for some $m$. For the largest such $m$, the \emph{depth} of $z_\partial$, let there be a neighborhood $\mathcal U$ of $z_\partial$ with $\psi_m\in C^1(\mathcal U\cap\mathcal Z)$ and $\dot\psi_m\ge0$ on $\mathcal U\cap\mathcal Z$.
Then every bounded solution stays in a compact subset of $\mathcal Z$ and exists for all $t\ge0$.
\end{lemma}

\begin{proof}
Suppose that a bounded solution does not stay in a compact subset of $\mathcal Z$. Then the closure of $z([0,t_{\max}))$, which is compact, meets $\partial\mathcal Z$ in a nonempty compact set $\mathcal A$, the set of boundary points to which the solution comes arbitrarily close.
For a contradiction, it suffices to find one point of $\mathcal A$ to which the solution does not come arbitrarily close.
We take the points of the largest depth $m$ in $\mathcal A$, which form the set $\mathcal A_m:=\{z\in\mathcal A:\psi_m(z)=0\}\neq\emptyset$, and show that $\psi_m$ stays bounded away from zero along the solution near $\mathcal A_m$.
Since no point of $\mathcal A$ is deeper, the assumption applies to the same function $\psi_m$ at every point of $\mathcal A_m$ and gives a neighborhood of each on which $\psi_m$ is continuously differentiable with $\dot\psi_m\ge0$.
By compactness of $\mathcal A_m$, the union of these neighborhoods contains a tube $\mathcal B_\delta(\mathcal A_m):=\{z:\operatorname{dist}(z,\mathcal A_m)<\delta\}$ with $\delta>0$, in which $\psi_m(z(t))$ does not decrease.
The points of the closure of $z([0,t_{\max}))$ at distance $\delta$ from $\mathcal A_m$ form a compact set on which $\psi_m>0$: those in $\mathcal Z$ by assumption, and those on $\partial\mathcal Z$ since they lie in $\mathcal A$ but not in $\mathcal A_m$. Hence $\psi_m\ge\varepsilon$ on this set for some $\varepsilon>0$.
While in the tube, the solution has either been there since $t=0$ or entered it at a time $t_e$ with $z(t_e)$ in this set, so continuity and monotonicity give $\psi_m(z(t))\ge\min\{\varepsilon,\psi_m(z(0))\}$.
Since $\psi_m$ is continuous and vanishes on $\mathcal A_m$, the solution does not come arbitrarily close to any point of $\mathcal A_m$, a contradiction.
Thus the solution stays in a compact subset of $\mathcal Z$ and exists for all $t\ge0$~\cite[Thm.~3.3]{khalil_nonlinear_2013}.
\end{proof}

\subsection{Lyapunov Solutions Near the Boundary}\label{sec:lyapunov}

The candidate functions of Sections~\ref{sec:escape} and~\ref{sec:preservation} are built from the critical eigenvalues, and by Proposition~\ref{prop:gradient} their derivatives along the \gls{pg} dynamics~\eqref{eq:gradient_dynamics} contain $P_i$ and $X$, which blow up at $\partial\mathcal K$.
Both sections need the leading-order form of these Lyapunov solutions near a boundary point (Lemma~\ref{lem:lyap}) and the fact that the joint input actuates every critical eigenvalue (Lemma~\ref{lem:actuation}).
Since the eigenvalues of the Lyapunov operator $F_\oplus$ of Section~\ref{sec:derivatives} combine pairs of eigenvalues of $F$, we first introduce stability margins for pairs of eigenvalues. Since eigenvalues need not be differentiable where they collide, we then describe the critical eigenvalues through the subspace they span.

\begin{definition}[Stability margins]\label{def:margins}
For $\lambda,\mu\in\mathbb C$, let
\begin{equation}\label{eq:margins}
\eta(\lambda,\mu):=
\begin{cases}
-(\bar\lambda+\mu), & \text{(CT)},\\
1-\bar\lambda\mu, & \text{(DT)},
\end{cases}
\qquad \eta(\lambda):=\eta(\lambda,\lambda).
\end{equation}
The \emph{stability margin} of the pair $(\lambda,\mu)$ is $\eta(\lambda,\mu)$, that of $\lambda$ is $\eta(\lambda)$, and that of $F(K)$ is $\eta_{\min}(K):=\min_{\lambda\in\sigma(F(K))}\eta(\lambda)$.
\end{definition}

Then $\eta(\lambda)=-2\operatorname{Re}\lambda$ resp.\ $1-|\lambda|^2$, so $\eta(\lambda)>0$ if and only if $\lambda$ lies in the stability region $\Cs$, and $K\in\mathcal K$ if and only if $\eta_{\min}(K)>0$.
On $\partial\Cs$ one has $\bar\lambda=-\lambda$ resp.\ $\bar\lambda=\lambda^{-1}$, hence
\begin{equation}\label{eq:margin_key}
\lambda\in\partial\Cs\ \text{or}\ \mu\in\partial\Cs:\qquad
\eta(\lambda,\mu)=0\iff\lambda=\mu .
\end{equation}

Near a boundary point, only eigenvalues close to $\partial\Cs$ make the margins small, so we separate them from the others.

\begin{definition}[Critical eigenvalues]\label{def:critical}
Let $K_\partial\in\partial\mathcal K$, and let $\Omega\subset\mathbb C$ be a union of open discs with disjoint closures, symmetric with respect to the real axis, around the eigenvalues of $F(K_\partial)$ on $\partial\Cs$, whose closures contain no other eigenvalue of $F(K_\partial)$.
For $K$ in a neighborhood of $K_\partial$ on which no eigenvalue of $F(K)$ lies on $\partial\Omega$, the \emph{critical eigenvalues} of $F(K)$ are its eigenvalues in $\Omega$, $n_{\mathrm c}$ is their total algebraic multiplicity, and the \emph{critical subspace} is the sum of their generalized eigenspaces.
\end{definition}

Such a neighborhood exists by continuity of the eigenvalues, and $n_{\mathrm c}$ is constant on it.
We describe the critical subspace by the Riesz projector onto it,
\begin{equation}
\Pi(K):=\frac{1}{2\pi\mathrm i}\oint_{\partial\Omega}\big(sI-F(K)\big)^{-1}ds,
\end{equation}
with $\partial\Omega$ positively oriented, which is real and analytic in $K$ on this neighborhood and commutes with $F(K)$~\cite[Ch.~II, \S1.4]{kato1995perturbation}.
There we fix analytic bases $V(K),W(K)\in\mathbb C^{n\times n_{\mathrm c}}$ and $V_0(K),W_0(K)\in\mathbb C^{n\times(n-n_{\mathrm c})}$ with $\Pi=VW^*$, $I-\Pi=V_0W_0^*$ and $[W,W_0]^*[V,V_0]=I$, e.g., by projecting fixed bases~\cite[Ch.~II]{kato1995perturbation}. %
With $\Lambda:=W^*FV$ and $\Lambda_0:=W_0^*FV_0$,
\begin{equation}\label{eq:blockdiag}
[W,W_0]^*F\,[V,V_0]=\operatorname{diag}(\Lambda,\Lambda_0).
\end{equation}
Thus $F$ splits into a block $\Lambda$, which carries exactly the critical eigenvalues and is analytic in $K$ even where they collide, and a block $\Lambda_0$, which carries the remaining eigenvalues. At $K_\partial$, the critical eigenvalues lie on $\partial\Cs$ and the remaining ones in $\Cs$, since $\sigma(F(K_\partial))\subset\overline{\Cs}$ by continuity.
Here, $\Omega$ and $n_{\mathrm c}$ are fixed by $K_\partial$, whereas $\Pi$, the bases, $\Lambda$, $\Lambda_0$, and the critical eigenvalues depend on $K$, and so do the quantities compressed to the critical subspace in what follows, which carry a subscript~$\mathrm c$. %

\begin{definition}[Simple boundary point]\label{def:simple}
A boundary point $K_\partial\in\partial\mathcal K$ is \emph{simple} if all eigenvalues of $F(K_\partial)$ on $\partial\Cs$ are algebraically simple.
\end{definition}

At a simple point, the critical eigenvalues $\lambda_1(K),\dots,\allowbreak\lambda_{n_{\mathrm c}}(K)$ are analytic near $K_\partial$, and so are their right and left eigenvectors $v_a(K)$, $w_a(K)$, normalized by $w_a^*v_b=\delta_{ab}$~\cite[Ch.~II, Thm.~5.16]{kato1995perturbation}.
We then take the eigenvector bases $V:=[v_1,\dots,v_{n_{\mathrm c}}]$ and $W:=[w_1,\dots,w_{n_{\mathrm c}}]$, so that $\Pi=\sum_{a=1}^{n_{\mathrm c}}v_aw_a^*$ is the sum of the modal projectors and $\Lambda=\operatorname{diag}(\lambda_1,\dots, \lambda_{n_{\mathrm c}})$.

Parts~(a) and~(b) of Lemma~\ref{lem:lyap} hold at every boundary point and are used in Section~\ref{sec:preservation}, and part~(c) makes the blow-up explicit at simple points for Section~\ref{sec:escape}.
\begin{lemma}[Lyapunov solutions near the boundary]\label{lem:lyap}
Let $K_\partial\in\partial\mathcal K$, and let $P_{i,\mathrm c}:=V^*P_iV$ and $M_{i,\mathrm c}:=V^*M_iV$ for $i\in\mathcal N$.
There is a neighborhood $\mathcal U$ of $K_\partial$ such that on $\mathcal U\cap\mathcal K$, for all $i\in\mathcal N$:
\begin{enumerate}
\item[(a)] \emph{Reduction:} $P_{i,\mathrm c}$ solves the reduced Lyapunov equation
\begin{equation}\label{eq:reduced}
\begin{cases}
0=\Lambda^*P_{i,\mathrm c}+P_{i,\mathrm c}\Lambda+M_{i,\mathrm c}, & \text{(CT)},\\
P_{i,\mathrm c}=\Lambda^*P_{i,\mathrm c}\Lambda+M_{i,\mathrm c}, & \text{(DT)},
\end{cases}
\end{equation}
and
\begin{equation}\label{eq:PM_reduced}
P_i=WP_{i,\mathrm c}W^*+\Delta_i,
\end{equation}
with $\Delta_i$ bounded on $\mathcal U\cap\mathcal K$.
\item[(b)] \emph{Blow-up:} $\lambda_{\min}(P_{i,\mathrm c}(K))\to\infty$ as $K\to K_\partial$.
\item[(c)] \emph{Simple points:} If $K_\partial$ is simple and $V,W$ are the eigenvector bases, then
\begin{equation}\label{eq:PM_simple}
\begin{aligned}
P_i&=\sum_{a=1}^{n_{\mathrm c}}\frac{v_a^*M_iv_a}{\eta(\lambda_a)}\,w_aw_a^*+\Delta'_i,\\
X&=\sum_{a=1}^{n_{\mathrm c}}\frac{w_a^*\Sigma_0w_a}{\eta(\lambda_a)}\,v_av_a^*+\Delta'_X,
\end{aligned}
\end{equation}
with $\Delta'_i$ and $\Delta'_X$ bounded on $\mathcal U\cap\mathcal K$.
\end{enumerate}
\end{lemma}

\begin{proof}
All three parts follow from one decoupling: in the coordinates~\eqref{eq:blockdiag}, the Lyapunov equation splits into blocks, and only the critical block couples two eigenvalues near $\partial\Cs$.
For square matrices $Y_1,Y_2$ let $\mathcal L_{Y_1,Y_2}(Y):=-Y_1^*Y-YY_2$ (\gls{ct}) resp.\ $Y-Y_1^*YY_2$ (\gls{dt}).
This linear operator has the eigenvalues $\eta(\lambda,\mu)$, with $\lambda\in\sigma(Y_1)$ and $\mu\in\sigma(Y_2)$~\cite[Sec.~2.5]{zhou_robust_1996}, so its inverse contains the factors $1/\eta(\lambda,\mu)$.
Write $[V,V_0]^*P_i[V,V_0]=\left[\begin{smallmatrix}P_{i,\mathrm c}&P_{0\mathrm c}^*\\ P_{0\mathrm c}&P_{00}
\end{smallmatrix}\right]$.
Since $[V,V_0]^{-1}=[W,W_0]^*$, multiplying~\eqref{eq:PM_lyap} by $[V,V_0]^*$ from the left and by $[V,V_0]$ from the right decouples it, by~\eqref{eq:blockdiag}, into
\begin{equation}\label{eq:blocks}\begin{gathered}
\mathcal L_{\Lambda,\Lambda}(P_{i,\mathrm c})=M_{i,\mathrm c},\qquad
\mathcal L_{\Lambda_0,\Lambda}(P_{0\mathrm c})=V_0^*M_iV,\\
\mathcal L_{\Lambda_0,\Lambda_0}(P_{00})=V_0^*M_iV_0 .
\end{gathered}\end{equation}

(a) The first equation of~\eqref{eq:blocks} is~\eqref{eq:reduced}.
At $K_\partial$, let $\lambda\in\sigma(\Lambda_0(K_\partial))\subset\Cs$.
Then $\eta(\lambda,\mu)\neq0$ for $\mu\in\sigma(\Lambda(K_\partial))\subset\partial\Cs$ by~\eqref{eq:margin_key}, since $\lambda\neq\mu$.
It is also nonzero for $\mu\in\Cs$, since then $\operatorname{Re}(\bar\lambda+\mu)<0$ resp.\ $|\bar\lambda\mu|<1$.
Hence $\mathcal L_{\Lambda_0,\Lambda}$ and $\mathcal L_{\Lambda_0,\Lambda_0}$ are invertible at $K_\partial$, their inverses are bounded on a neighborhood $\mathcal U$ by continuity, and so are $P_{0\mathrm c}$ and $P_{00}$.
Transforming back with $P_i=[W,W_0]\big([V,V_0]^*P_i[V,V_0]\big)[W,W_0]^*$ gives~\eqref{eq:PM_reduced} with $\Delta_i:=WP_{0\mathrm c}^*W_0^*+W_0P_{0\mathrm c}W^*+W_0P_{00}W_0^*$.

(b) The reduced equation~\eqref{eq:reduced} ties $P_{i,\mathrm c}^{-1}$ to the critical eigenvalues, whose margins vanish at $K_\partial$.
Since $M_i\succeq Q_i\succ0$ (Assumption~\ref{ass:cost}) and $V$ has full column rank, $M_{i,\mathrm c}\succeq c_1I$ near $K_\partial$, and $P_{i,\mathrm c}=V^*P_iV\succ0$.
In \gls{ct}, we multiply~\eqref{eq:reduced} by $P_{i,\mathrm c}^{-1}$ from the left and take the trace. Since $\tr(P_{i,\mathrm c}^{-1}\Lambda^*P_{i,\mathrm c})=\tr\Lambda^*$ and $\tr\Lambda=\tr(F\Pi)$ is real,
\begin{equation}
-2\tr\Lambda=\tr(P_{i,\mathrm c}^{-1}M_{i,\mathrm c})\ge c_1\tr(P_{i,\mathrm c}^{-1})\ge\frac{c_1}{\lambda_{\min}(P_{i,\mathrm c})} .
\end{equation}
In \gls{dt}, multiplying~\eqref{eq:reduced} by $P_{i,\mathrm c}^{-1/2}$ from both sides gives $I-Y=P_{i,\mathrm c}^{-1/2}\Lambda^*P_{i,\mathrm c}\Lambda P_{i,\mathrm c}^{-1/2}\succeq0$ with $Y:=P_{i,\mathrm c}^{-1/2}M_{i,\mathrm c}P_{i,\mathrm c}^{-1/2}\succeq c_1P_{i,\mathrm c}^{-1}$.
The eigenvalues of $Y$ thus lie in $(0,1]$, and $\lambda_{\max}(Y)\ge c_1/\lambda_{\min}(P_{i,\mathrm c})$. Taking determinants,
\begin{equation}
|\det\Lambda|^2=\det(I-Y)\le1-\lambda_{\max}(Y)\le1-\frac{c_1}{\lambda_{\min}(P_{i,\mathrm c})} .
\end{equation}
As $K\to K_\partial$, $\tr\Lambda\to0$ resp.\ $|\det\Lambda|\to1$, since $\sigma(\Lambda(K_\partial))\subset\partial\Cs$, so $\lambda_{\min}(P_{i,\mathrm c})\to\infty$.

(c) With $\Lambda$ diagonal, the first equation of~\eqref{eq:blocks} decouples entrywise into $\eta(\lambda_a,\lambda_b)(P_{i,\mathrm c})_{ab}=v_a^*M_iv_b$, $a,b=1,\dots,n_{\mathrm c}$, and~\eqref{eq:PM_reduced} becomes
\begin{equation}\label{eq:PM_reduced_simple}
P_i=\sum_{a,b=1}^{n_{\mathrm c}}\frac{v_a^*M_iv_b}{\eta(\lambda_a,\lambda_b)}\,w_aw_b^*+\Delta_i.
\end{equation}
For $a\neq b$, $\eta(\lambda_a,\lambda_b)$ is bounded away from zero near $K_\partial$ by~\eqref{eq:margin_key}, since $\lambda_a(K_\partial)\neq\lambda_b(K_\partial)$ and $\lambda_a(K_\partial)\in\partial\Cs$.
These terms join the remainder $\Delta'_i = \Delta_i+\sum_{a\neq b}\frac{v_a^*M_iv_b}{\eta(\lambda_a,\lambda_b)}w_aw_b^*$, which gives the claim for $P_i$.
For $X$, note that $F^\top W=W\Lambda^*$, $V^*F^\top=\Lambda^*V^*$, and $[V,V_0]^*[W,W_0]=I$.
The same arguments therefore apply with $(V,W,\Lambda)$ replaced by $(W,V,\Lambda^*)$ and $M_i$ by $\Sigma_0$, where the diagonal margins are unchanged since $\eta(\bar\lambda)=\eta(\lambda)$.
\end{proof}

Since $\dot F=-\sum_{i\in\mathcal N}B_i\dot K_i$, the players can move a critical eigenvalue only if their inputs act on it, which the next lemma guarantees at every boundary point.

\begin{lemma}[Actuation]\label{lem:actuation}
Let $K_\partial\in\partial\mathcal K$, and let $B_{i,\mathrm c}(K):=W(K)^*B_i$ for $i\in\mathcal N$ and $B_{\mathrm c}:=[B_{1,\mathrm c},\dots,B_{N,\mathrm c}]$ be the \emph{critical input matrices}.
Then every left eigenvector $y$ of $F(K_\partial)$ with eigenvalue $\lambda\in\partial\Cs$ satisfies
\begin{equation}\label{eq:pbh}
y^*[B_1,\dots,B_N]\neq0,
\end{equation}
i.e., every critical eigenvalue of $F(K_\partial)$ is actuated by some player, and $B_{\mathrm c}(K_\partial)\neq0$.
\end{lemma}

\begin{proof}
If $y^*[B_1,\dots,B_N]$ were zero, then $y^*A=y^*(F+\sum_iB_iK_i)=\lambda y^*$ at $K=K_\partial$ with $\lambda\notin\Cs$, which Assumption~\ref{ass:system} excludes by the Hautus lemma.
Since $\lambda\in\Omega$, $y^*\Pi(K_\partial)=y^*$, and with $\Pi=VW^*$, moreover $y^*[B_1,\dots,B_N]=y^*VB_{\mathrm c}$ at $K_\partial$, so $B_{\mathrm c}(K_\partial)\neq0$.
\end{proof}

\subsection{Finite-Time Loss Under Vanilla PG}\label{sec:escape}

To show that vanilla \gls{pg}, and every \gls{pg} whose preconditioners have positive definite limits at the boundary, can lose closed-loop stability, we construct a function for Lemma~\ref{lem:escape} near a simple boundary point $K_\partial$.
Since closed-loop stability is lost where a critical eigenvalue reaches $\partial\Cs$, we first describe how the margins of the critical eigenvalues evolve and influence each other.
Complex-conjugate eigenvalues have the same margin, so we group them into modes.

\begin{definition}[Critical modes]\label{def:modes}
Let $K_\partial$ be a simple boundary point. A real critical eigenvalue or a complex-conjugate pair of critical eigenvalues forms a \emph{critical mode}, whose \emph{margin} is the stability margin of its eigenvalues, and $n_{\mathrm m}$ denotes the number of critical modes.
\end{definition}

We use the eigenvector bases of Section~\ref{sec:lyapunov} and order the critical eigenvalues such that $\lambda_1,\dots,\lambda_{n_{\mathrm m}}$ represent the modes, i.e., the real ones and, of each pair, the one with positive imaginary part, and $\lambda_{n_{\mathrm m}+1},\dots,\lambda_{n_{\mathrm c}}$ are the conjugates of the latter.
For $a=1,\dots,n_{\mathrm c}$, let $a'$ be the index with $\lambda_{a'}=\bar\lambda_a$, so $a'=a$ if $\lambda_a$ is real.
For $a'\neq a$ we choose $v_{a'}=\bar v_a$ and $w_{a'}=\bar w_a$.
The margin of mode $a=1,\dots,n_{\mathrm m}$ is $\eta_a:=\eta(\lambda_a)=\eta(\lambda_{a'})$.

Near $K_\partial$, $P_i$ and $X$ grow like $1/\eta_b$ along the eigenvectors of each critical mode $b$ (Lemma~\ref{lem:lyap}(c)), and the gradient~\eqref{eq:gradient} contains their product.
We collect the leading coefficients of these products in an interaction matrix, through which, as Lemma~\ref{lem:margins} shows, each margin $\eta_b$ enters the derivative of every margin $\eta_a$ along~\eqref{eq:gradient_dynamics}.

\begin{definition}[Interaction matrix]\label{def:interaction}
Let $K_\partial$ be a simple boundary point with $n_{\mathrm m}$ critical modes. For $K\in\mathcal K$ near $K_\partial$, the \emph{interaction matrix} $D(K)\in\mathbb R^{n_{\mathrm m}\times n_{\mathrm m}}$ has the entries
\begin{equation}\label{eq:interaction}
\begin{aligned}
D_{ab}:={}&4\sum_{i\in\mathcal N}\gamma_i\sum_{c\in\{b,b'\}}(v_c^*M_iv_c)(w_c^*\Sigma_0w_c)\\
&\cdot\operatorname{Re}\big(\bar\varphi_a\varphi_c\,(w_a^*B_iC_i^uB_i^\top w_c)(v_c^*C_i^xv_a)\big)
\end{aligned}
\end{equation}
for $a,b=1,\dots,n_{\mathrm m}$, where $\varphi_c:=1$ (\gls{ct}) resp.\ $\lambda_c$ (\gls{dt}), and the inner sum has one term if $\lambda_b$ is real and two if $\lambda_b$ represents a pair.
\end{definition}

The first two factors are player~$i$'s cost weight on mode~$c$ and the excitation of mode~$c$ by the initial state, the coefficients of the blow-up of $P_i$ and $X$ in Lemma~\ref{lem:lyap}(c).
An off-diagonal entry is nonzero only if a player's input couples two critical modes and their eigenvectors are not orthogonal in the $C_i^x$ inner product, which for vanilla \gls{pg} requires a nonnormal $F(K_\partial)$.
The next lemma gives the margin dynamics as a leading term in $D$ plus a lower-order remainder and bounds the speed of the gains, which~(E3) of Lemma~\ref{lem:escape} requires.

\begin{lemma}[Margin dynamics]\label{lem:margins}
Let $K_\partial$ be a simple boundary point with $n_{\mathrm m}$ critical modes and margins $\eta_1,\dots,\eta_{n_{\mathrm m}}$, and let all $C_i^u,C_i^x$ extend continuously to $K_\partial$ with positive definite values there.
Then the interaction matrix $D$ extends continuously to $K_\partial$, and $D_\partial:=D(K_\partial)$ has positive diagonal entries.
Moreover, there are a neighborhood $\mathcal U$ of $K_\partial$ and $c_\rho,c_K>0$ such that, along~\eqref{eq:gradient_dynamics} in $\mathcal U\cap\mathcal K$,
\begin{equation}\label{eq:margin_dyn}
\begin{gathered}
\dot\eta_a=\sum_{b=1}^{n_{\mathrm m}}D_{ab}(K)\,\eta_b^{-2}+\rho_a,\qquad a=1,\dots,n_{\mathrm m},\\
|\rho_a|\le c_\rho\sum_{b=1}^{n_{\mathrm m}}\eta_b^{-1},\qquad
\|\dot K\|\le c_K\sum_{b=1}^{n_{\mathrm m}}\eta_b^{-2} .
\end{gathered}
\end{equation}
\end{lemma}

\begin{proof}
Inserting the blow-up of $P_i$ and $X$ from Lemma~\ref{lem:lyap}(c) into the eigenvalue sensitivity $\dot\lambda_a=w_a^*\dot Fv_a$ gives~\eqref{eq:margin_dyn}, and the Cauchy--Schwarz inequality and Lemma~\ref{lem:actuation} give $D_{\partial,aa}>0$. The details are given in the Appendix.
\end{proof}

Our candidate for Lemma~\ref{lem:escape} is the weighted margin sum
\begin{equation}\label{eq:psi_beta}
\psi_\beta:=\beta^\top\eta=\sum_{a=1}^{n_{\mathrm m}}\beta_a\eta_a,\quad \eta:=[\eta_1;\dots;\eta_{n_{\mathrm m}}],\quad \beta\in\mathbb R^{n_{\mathrm m}}_{>0},
\end{equation}
which is positive on $\mathcal K$ near $K_\partial$ and tends to zero as $K\to K_\partial$.
With Lemma~\ref{lem:margins}, $\dot\psi_\beta=\sum_b(D^\top\beta)_b\eta_b^{-2}+O\big(\sum_b\eta_b^{-1}\big)$, so the conditions of Lemma~\ref{lem:escape} for $\psi_\beta$ reduce to a sign condition on $D_\partial^\top\beta$.

\begin{theorem}[Escape certificate]\label{thm:escape}
Let $K_\partial$ be a simple boundary point, let all $C_i^u,C_i^x$ extend continuously to $K_\partial$ with positive definite values there, as for vanilla \gls{pg}, and let $D_\partial$ be as in Lemma~\ref{lem:margins}.
If there is $\beta\in\mathbb R^{n_{\mathrm m}}_{>0}$ with $D_\partial^\top\beta<0$, then there is $r'>0$ such that every solution of~\eqref{eq:gradient_dynamics} with $K(0)\in\mathcal K\cap \mathcal B_{r'}(K_\partial)$ escapes through $\partial\mathcal K$, i.e., loses closed-loop stability in finite time.
\end{theorem}

\begin{proof}
Let $c_\beta:=\min_b\big(-(D_\partial^\top\beta)_b\big)>0$, take $\mathcal U,c_\rho,c_K$ from Lemma~\ref{lem:margins}, and let $c_1:=c_\rho\sum_a\beta_a$.
By~\eqref{eq:margin_dyn}, $|\sum_a\beta_a\rho_a|\le c_1\sum_b\eta_b^{-1}=\sum_bc_1\eta_b\,\eta_b^{-2}$, so
\begin{equation}
\dot\psi_\beta\le\sum_{b=1}^{n_{\mathrm m}}\big((D^\top\beta)_b+c_1\eta_b\big)\eta_b^{-2}.
\end{equation}
At $K_\partial$, each bracket equals $(D_\partial^\top\beta)_b\le-c_\beta$, since $\eta_b(K_\partial)=0$.
By continuity of $D$ and $\eta_b$, there is $r>0$ with $\mathcal B_r(K_\partial)\subseteq\mathcal U$ such that, on $\mathcal B_r(K_\partial)\cap\mathcal K$, each bracket is at most $-c_\beta/2$ and all $\eta_b\le1$.
We verify (E1)--(E3) of Lemma~\ref{lem:escape} for $\mathcal Z=\mathcal K$, the vector field $f$ of~\eqref{eq:gradient_dynamics} and $\psi_\beta$ on $\mathcal B_r(K_\partial)\cap\mathcal K$.
(E1) holds since $\eta_b>0$ on $\mathcal K$.
Since $\dot\psi_\beta\le-\frac12c_\beta\sum_b\eta_b^{-2}$ and $\eta_b^{-2}\ge1$, (E2) holds with $c_\psi:=c_\beta/2$.
Finally, $\|\dot K\|\le c_K\sum_b\eta_b^{-2}\le(2c_K/c_\beta)(-\dot\psi_\beta)$ gives (E3) with $c_L:=2c_K/c_\beta$.
Since $\psi_\beta(K)\to0$ as $K\to K_\partial$, there is $r'\le r/2$ with $c_L\psi_\beta<r/2$ on $\mathcal B_{r'}(K_\partial)\cap\mathcal K$.
Every $K(0)\in \mathcal B_{r'}(K_\partial)\cap\mathcal K$ thus satisfies the hypothesis of Lemma~\ref{lem:escape}, and this set is nonempty since $K_\partial\in\partial\mathcal K$.
\end{proof}

\begin{corollary}[Number of critical modes]\label{cor:modes}
Let $K_\partial$ be a simple boundary point with $n_{\mathrm m}$ critical modes, and let the preconditioners be as in Theorem~\ref{thm:escape}.
\begin{enumerate}
\item[(a)] If $n_{\mathrm m}=1$, no solution of~\eqref{eq:gradient_dynamics} converges to $K_\partial$.
\item[(b)] If $n_{\mathrm m}=2$, a certificate $\beta$ as in Theorem~\ref{thm:escape} exists if and only if $D_{\partial,12},D_{\partial,21}<0$ and $D_{\partial,11}D_{\partial,22}<D_{\partial,12}D_{\partial,21}$.
\end{enumerate}
\end{corollary}

\begin{proof}
(a) For $n_{\mathrm m}=1$, \eqref{eq:margin_dyn} and continuity give $\dot\eta_1\ge\frac12D_{\partial,11}\eta_1^{-2}>0$ on a neighborhood of $K_\partial$, so $\eta_1(K(t))$ increases once $K(t)$ stays in it and cannot tend to zero.

(b) Write $D_\partial=\left[\begin{smallmatrix}\alpha_1&-\alpha_{12}\\
-\alpha_{21}&\alpha_2\end{smallmatrix}\right]$ with $\alpha_1,\alpha_2>0$. Then $D_\partial^\top\beta<0$ reads $\alpha_1\beta_1<\alpha_{21}\beta_2$ and $\alpha_2\beta_2<\alpha_{12}\beta_1$. For $\beta>0$, this requires $\alpha_{12},\alpha_{21}>0$ and $\alpha_1/\alpha_{21}<\beta_2/\beta_1<\alpha_{12}/\alpha_2$, which is solvable if and only if $\alpha_1\alpha_2<\alpha_{12}\alpha_{21}$.
\end{proof}

Thus, for such preconditioners, finite-time loss of closed-loop stability at a simple boundary point requires at least two critical modes, hence $n\ge3$ in \gls{ct}, where at most one critical mode is real since $0$ is the only real point of $\partial\Cs$, and $n\ge2$ in \gls{dt}, as in the games of Section~\ref{sec:stability_example} that meet the certificate.
For $n=1$, every boundary point is simple with one critical mode, so by Corollary~\ref{cor:modes}(a) no solution converges to a point of $\partial\mathcal K$. This is consistent with the global convergence result for vanilla \gls{pg} in scalar two-player games in~\cite{salizzoni2025convergence}.

\subsection{Preservation Under Natural and Quasi-Newton PG}\label{sec:preservation}

To show that natural and quasi-Newton \gls{pg} never lose closed-loop stability at a finite gain, we need a function for Lemma~\ref{lem:bounded} near every boundary point, including points where critical eigenvalues collide.
For $C_i^x=X^{-1}$, the state correlation matrix, which produces the off-diagonal entries of the interaction matrix $D$, cancels in the \gls{pg} dynamics, so near a simple boundary point each margin grows and the point cannot be reached.
Near colliding eigenvalues, however, the stability margin of the colliding pair becomes small as well, so $P_i$ couples them in the same way, and a single margin can shrink, as we also observed numerically.
At the collisions themselves, the individual margins are not even differentiable.
We therefore track the critical eigenvalues as a whole through their total margin.

\begin{definition}[Total critical margin]\label{def:psi}
Let $K_\partial\in\partial\mathcal K$. For $K$ near $K_\partial$, the \emph{total critical margin} is
\begin{equation}\label{eq:psi}
\psi(K):=
\begin{cases}
-\tr\Lambda(K), & \text{(CT)},\\
-\ln|\det\Lambda(K)|, & \text{(DT)},
\end{cases}
\end{equation}
where $\Lambda(K)$ is the compression of $F(K)$ to the critical subspace (Section~\ref{sec:lyapunov}).
\end{definition}

Unlike the individual margins, $\psi$ is analytic near every $K_\partial$, since $\tr\Lambda=\tr(F\Pi)$ and $\det\Lambda=\det(F\Pi+I-\Pi)$ are real and analytic, and $\det\Lambda\neq0$ near $K_\partial$ in \gls{dt}.

The next lemma shows that $\psi$ indeed grows near $K_\partial$ for $C_i^x=X^{-1}$.
The growth stems from the players whose input acts on the critical subspace, i.e., $B_{i,\mathrm c}(K_\partial)\neq0$, which exist by Lemma~\ref{lem:actuation}.
The lemma therefore needs one of them whose $C_i^u$ is not dominated by the $C_j^u$ of the other players.
This covers natural and quasi-Newton \gls{pg} and every $C_i^u$ with a positive definite limit at $K_\partial$, also if the players choose differently, e.g., some natural and others quasi-Newton \gls{pg}.

\begin{lemma}[Growth of the total critical margin]\label{lem:groupsum}
Let $K_\partial\in\partial\mathcal K$, let $\psi$ be the total critical margin~\eqref{eq:psi}, let $C_i^x=X^{-1}$ for all $i\in\mathcal N$, and let there be a neighborhood $\mathcal U$ of $K_\partial$, $c>0$, and a player $i$ with $B_{i,\mathrm c}(K_\partial)\neq0$ such that
\begin{equation}\label{eq:Cu_bounds}
\|C_j^u\|\,(C_i^u)^{-1}\preceq c\,(I+B_i^\top P_iB_i)\qquad\forall j\in\mathcal N
\end{equation}
on $\mathcal U\cap\mathcal K$. Then there is a neighborhood $\mathcal U'\subseteq\mathcal U$ of $K_\partial$ with $\dot\psi>0$ along~\eqref{eq:gradient_dynamics} on $\mathcal U'\cap\mathcal K$.
\end{lemma}

\begin{proof}
Inserting the reduction of $P_i$ from Lemma~\ref{lem:lyap}(a) into the derivative of $\psi$ gives, for each player, a nonnegative term quadratic in $B_{i,\mathrm c}$ with the coefficient $P_{i,\mathrm c}$, which blows up by Lemma~\ref{lem:lyap}(b), and an indefinite remainder linear in $B_{i,\mathrm c}$. Since a quadratic with a blowing-up coefficient falls below a linear term only by a vanishing amount, the quadratic terms dominate all remainders under~\eqref{eq:Cu_bounds}, so $\dot\psi>0$. The details are given in the Appendix.
\end{proof}

\begin{theorem}[Preservation of closed-loop stability]\label{thm:preservation}
Let $C_i^x=X^{-1}$ for all $i\in\mathcal N$, and let the $C_i^u$ satisfy the assumption of Lemma~\ref{lem:groupsum} at every point of $\partial\mathcal K$.
Then every bounded solution of~\eqref{eq:gradient_dynamics} stays in a compact subset of $\mathcal K$ and exists for all $t\ge0$, so $\eta_{\min}(K(t))$ is bounded away from zero, i.e., closed-loop stability is never lost at a finite gain. In particular, this holds for natural and quasi-Newton \gls{pg} (Definition~\ref{def:variants}) in \gls{ct} and \gls{dt}.
\end{theorem}

\begin{proof}
For $m=1,\dots,n$, let $\psi_m(K)$ be the sum of the $m$ smallest values of $-\operatorname{Re}\lambda$ resp.\ $-\ln|\lambda|$ over $\lambda\in\sigma(F(K))$, counted with multiplicity.
These functions are continuous on $\overline{\mathcal K}$, since the eigenvalues depend continuously on $K$. They take values in $[0,\infty]$ and are positive on $\mathcal K$.
Fix $K_\partial\in\partial\mathcal K$. Exactly $n_{\mathrm c}=n_{\mathrm c}(K_\partial)$ eigenvalues of $F(K_\partial)$ lie on $\partial\Cs$, so the depth of $K_\partial$ is $n_{\mathrm c}$.
Near $K_\partial$, the critical eigenvalues are close to $\partial\Cs$ and the remaining ones stay away from it, so $\psi_{n_{\mathrm c}}$ is the sum over the critical eigenvalues, i.e., the total critical margin~\eqref{eq:psi}, and Lemma~\ref{lem:groupsum} gives $\dot\psi_{n_{\mathrm c}}\ge0$ there.
Since $K_\partial$ is arbitrary, Lemma~\ref{lem:bounded} applies.

Natural and quasi-Newton \gls{pg} satisfy the assumption of Theorem~\ref{thm:preservation} with any player $i$ with $B_{i,\mathrm c}(K_\partial)\neq0$, which exists by Lemma~\ref{lem:actuation}: since $R_{ii}\succ0$ and $B_i^\top P_iB_i\succeq0$, all $\|C_j^u\|$ are bounded and $(C_i^u)^{-1}\preceq c\,(I+B_i^\top P_iB_i)$.
\end{proof}

By Theorems~\ref{thm:preservation} and~\ref{thm:nash_stationarity}, a convergent solution of natural or quasi-Newton \gls{pg} ends at an \gls{fne}.

\begin{remark}[Online learning]\label{rem:online}
Closed-loop stability along a trajectory concerns the frozen gains $K(t)$.
In online learning, the system is driven by the adapting gains, $\dot x(\tau)=F(K(\varepsilon\tau))x(\tau)$ resp.\ $x(\tau+1)=F(K(\varepsilon\tau))x(\tau)$, where $\varepsilon>0$ relates the time scales of learning and system.
Along a solution that stays in a compact subset of $\mathcal K$, e.g., every bounded solution of natural or quasi-Newton \gls{pg} (Theorem~\ref{thm:preservation}) or one that converges to a limit cycle in $\mathcal K$ (Section~\ref{sec:local_hopf}), $\dot K$ is bounded and the stability margin is bounded away from zero, so the system is exponentially stable for sufficiently slow learning by the theory of slowly varying systems~\cite[Sec.~9.6]{khalil_nonlinear_2013}.
Vanilla \gls{pg} offers no such guarantee, since its solutions can escape through $\partial\mathcal K$.
\end{remark}

\subsection{Examples: Loss Versus Preservation}\label{sec:stability_example}

We illustrate Theorems~\ref{thm:escape} and~\ref{thm:preservation} in two games with $N=2$ players and scalar inputs, with learning rates $\gamma_i=1$ in all simulations.
We start with \gls{dt}, where a simple boundary point with two critical modes needs only $n=2$.

\emph{\gls{dt}, $n=2$:} Let $v_1=[1;0]$, $v_2=[1;1]/\sqrt2$, $w_1=[1;-1]$, and $w_2=[0;\sqrt2]$, so that $w_a^\top v_b=\delta_{ab}$, and
\begin{equation}\begin{gathered}\label{eq:game_dt}
A:=v_1w_1^\top-v_2w_2^\top=\left[\begin{smallmatrix}1&-2\\0&-1\end{smallmatrix}\right],\\
B_1:=v_1+4v_2=\left[\begin{smallmatrix}1+2\sqrt2\\2\sqrt2\end{smallmatrix}\right],\\
B_2:=4v_1+v_2=\left[\begin{smallmatrix}4+1/\sqrt2\\1/\sqrt2\end{smallmatrix}\right],\\
Q_1:=16w_1w_1^\top+w_2w_2^\top=\left[\begin{smallmatrix}16&-16\\-16&18\end{smallmatrix}\right],\\
Q_2:=w_1w_1^\top+16w_2w_2^\top=\left[\begin{smallmatrix}1&-1\\-1&33\end{smallmatrix}\right],\\
R_{11}=R_{22}=1,\qquad R_{12}=R_{21}=3,\qquad \Sigma_0=I.
\end{gathered}\end{equation}

Player~1 weights the eigenvalue $+1$ by a factor $16$ more than the eigenvalue $-1$, but its input acts more strongly on the latter ($w_2^\top B_1=4>1=w_1^\top B_1$).
Player~2 is the mirror image.
Each player thus moves its gain to stabilize the eigenvalue it weights most, but acts mainly on the other eigenvalue, and this move destabilizes the eigenvalue that the other player weights most.
The gain $K_\partial=0$ is a simple boundary point with the eigenvalues $+1$ and $-1$ of $F(K_\partial)=A$, i.e., $n_{\mathrm m}=2$ real modes.
Evaluating~\eqref{eq:interaction} for vanilla \gls{pg} at $K_\partial$, where $M_i=Q_i$, gives $D_\partial=16\left[\begin{smallmatrix}16&-17\sqrt2\\-17\sqrt2&16\end{smallmatrix}\right]$.
The off-diagonal entries are negative because $\lambda_1\lambda_2=-1$, and nonzero because $v_1^\top v_2=1/\sqrt2\neq0$ (nonnormality of $A$) and $(w_1^\top B_i)(w_2^\top B_i)=4\neq0$ (actuation coupling).
Since $17\sqrt2>16$, Corollary~\ref{cor:modes}(b) gives a certificate, e.g., $\beta=[1;1]$.

\emph{\gls{ct}, $n=3$:} Two critical modes at a simple boundary point require the eigenvalue $0$ and a pair, say $\pm\mathrm i$.
Let $v_1=[-1;0;0]$, $v_2=[1;1;\mathrm i]/\sqrt2$, $w_1=[-1;1;0]$, and $w_2=[0;1;\mathrm i]/\sqrt2$, so that $w_a^*v_b=\delta_{ab}$, also for $\bar v_2,\bar w_2$. With $\tilde v_2:=\sqrt2v_2$ and $\tilde w_2:=\sqrt2w_2$, let
\begin{equation}\begin{gathered}\label{eq:game_ct}
A:=\operatorname{Re}(\mathrm i\,\tilde v_2\tilde w_2^*)=\left[\begin{smallmatrix}0&0&1\\0&0&1\\0&-1&0\end{smallmatrix}\right],\\
B_1:=v_1+4\operatorname{Re}\tilde v_2=\left[\begin{smallmatrix}3\\4\\0\end{smallmatrix}\right],\\
B_2:=4v_1+\operatorname{Re}\tilde v_2=\left[\begin{smallmatrix}-3\\1\\0\end{smallmatrix}\right],\\
Q_1:=16w_1w_1^\top+\operatorname{Re}(\tilde w_2\tilde w_2^*)=\left[\begin{smallmatrix}16&-16&0\\-16&17&0\\0&0&1\end{smallmatrix}\right],\\
Q_2:=w_1w_1^\top+16\operatorname{Re}(\tilde w_2\tilde w_2^*)=\left[\begin{smallmatrix}1&-1&0\\-1&17&0\\0&0&16\end{smallmatrix}\right],\\
R_{11}=R_{22}=1,\qquad R_{12}=R_{21}=3,\qquad \Sigma_0=I.
\end{gathered}\end{equation}
Then $Av_1=0$ and $Av_2=\mathrm iv_2$, and again $v_1^*v_2\neq0$.
Evaluating~\eqref{eq:interaction} gives $D_\partial=16\left[\begin{smallmatrix}16&-17\\-17&8
\end{smallmatrix}\right]$, so a certificate exists again, since $17^2>16\cdot8$, e.g., $\beta=[1;\sqrt2]$.

\begin{corollary}[Loss under vanilla \gls{pg}]\label{cor:vanilla}
In the games~\eqref{eq:game_dt} and~\eqref{eq:game_ct}, every solution of vanilla \gls{pg} with $K(0)\in\mathcal K$ sufficiently close to $K_\partial=0$ escapes through $\partial\mathcal K$, i.e., loses closed-loop stability in finite time.
\end{corollary}
\begin{proof}
Pole placement for the controllable pair $(A,B_1)$ gives stabilizing gains arbitrarily close to $K_\partial=0$, so $K_\partial\in\partial\mathcal K$, and Theorem~\ref{thm:escape} applies with the certificates $\beta$ above.
\end{proof}

\begin{figure}[t]\centering
\includegraphics[width=\columnwidth]{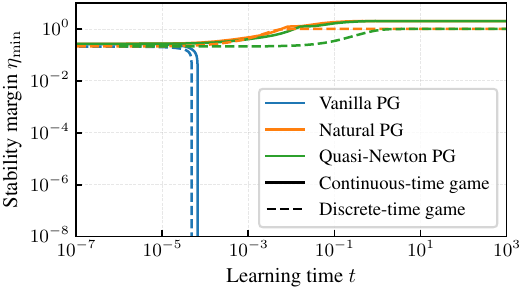}
\caption{\unboldmath Closed-loop stability margin $\eta_{\min}$ in the games of Section~\ref{sec:stability_example} for vanilla, natural, and quasi-Newton \gls{pg} from the initial gains~\eqref{eq:initial_gains} in \gls{ct} (solid) and \gls{dt} (dashed).
Vanilla \gls{pg} loses closed-loop stability at a finite learning time, whereas natural and quasi-Newton \gls{pg} converge to an \gls{fne}.}
\label{fig:margins}
\end{figure}

Fig.~\ref{fig:margins} shows simulations from the initial gains
\begin{equation}\label{eq:initial_gains}
[K_1(0);K_2(0)]=10^{-2}\begin{cases}
\left[\begin{smallmatrix}10&-2&-7\\-7&0&4\end{smallmatrix}\right], & \text{(CT)},\\[4pt]
\left[\begin{smallmatrix}-8&3\\4&5\end{smallmatrix}\right], & \text{(DT)},
\end{cases}
\end{equation}
whose smallest margins are as large as $0.27$ resp.\ $0.21$.
Vanilla \gls{pg} reaches $\partial\mathcal K$ at $t\approx7\cdot10^{-5}$ resp.\ $5\cdot10^{-5}$, at a boundary point with two critical modes at which the certificate holds.
Natural and quasi-Newton \gls{pg} keep closed-loop stability, in line with Theorem~\ref{thm:preservation}, and converge to an \gls{fne}.
Together with Theorems~\ref{thm:escape} and~\ref{thm:preservation}, these games show that the metric decides whether closed-loop stability can be lost at a finite gain, whereas the time domain of the system~\eqref{eq:dynamics} does not.

\section{Conclusion}
\label{sec:conclusion}

We analyzed preconditioned \gls{pg} dynamics in infinite-horizon general-sum \gls{lq} games with \gls{ct} or \gls{dt} systems, in which learning rates and preconditioners set the metric in which the players follow their gradients. For every metric, the stationary points are exactly the \glspl{fne}, and none of them is purely repelling. However, unlike in the single-player case, the metric can change the qualitative behavior of learning, whereas all behaviors we identified occur in both time domains.

For local convergence, the game decides whether the metric matters.
If the game is locally monotone, local convergence to a hyperbolic \gls{fne} holds for every metric, and if it is potential-like, either for every metric or for none.
For general games, the curvature of the players' own costs biases \gls{pg} toward local convergence: our sufficient condition guarantees it if the cycles of coupling among the players are weak relative to this curvature, and it makes explicit how the metric weights this coupling.
Where it fails, the metric can even decide whether nearby trajectories converge to an \gls{fne} or settle on a limit cycle, and such limit cycles can emerge from Hopf bifurcations of \glspl{fne}.
Along such limit cycles, the gains stay stabilizing, so nonconvergence and loss of closed-loop stability are distinct phenomena. 

For closed-loop stability, the metric is decisive.
All costs diverge at the boundary of the set of stabilizing gains but, counterintuitively, do not act as barriers, since the other players' adaptation can raise a player's cost faster than its own descent lowers it. 
Under vanilla \gls{pg}, the state correlation matrix in each player's gradient lets the response to one nearly unstable mode destabilize another, so closed-loop stability can be lost in finite time.
Natural and quasi-Newton \gls{pg} take this matrix as the state factor of their metric and never lose closed-loop stability at a finite gain.
In \gls{lq} games, \gls{pg} thus loses two guarantees of the single-player case, convergence and closed-loop stability during learning. No metric restores the former, but the right one restores the latter.

\appendix

Throughout, $K\in\mathcal K$, and partial derivatives with respect to $\vect(K_j)$ are taken with the other gains fixed, so that $\partial\vect(F)/\partial\vect(K_j)=-(I_n\otimes B_j)$. We use $\vect(Y_1Y_2Y_3)=(Y_3^\top\otimes Y_1)\vect(Y_2)$ and $\vect(Y^\top)=T_{n,n}\vect(Y)$ for $Y\in\mathbb R^{n\times n}$. Since $T_{n,n}(Y_1\otimes Y_2)T_{n,n}=Y_2\otimes Y_1$ for $Y_1,Y_2\in\mathbb R^{n\times n}$, the symmetric matrix $T_{n,n}$ commutes with $F_\oplus$, and hence $\tilde F_\oplus^{-\top}=(T_{n,n}+I_{n^2})F_\oplus^{-\top}=F_\oplus^{-\top}(T_{n,n}+I_{n^2})$.

\emph{Proof of Lemma~\ref{lem:lyapunov_derivative} (partial derivatives of the Lyapunov residuals):} For fixed $P$, $\vect(PF)=(I_n\otimes P)\vect(F)$, and the transposed term $F^\top P$ contributes the factor $T_{n,n}$, so that in \gls{ct}
\begin{equation}
\frac{\partial\vect(F^\top P+PF)}{\partial\vect(K_j)}=-(T_{n,n}+I_{n^2})(I_n\otimes PB_j).
\end{equation}
Likewise, $\partial\vect(M_i)/\partial\vect(K_j)=(T_{n,n}+I_{n^2})(I_n\otimes K_j^\top R_{ij})$, so~\eqref{eq:def_error} gives $\partial\vect(L_P)/\partial\vect(K_j)=(T_{n,n}+I_{n^2})(I_n\otimes E_{ij}^\top)$ at $P=P_i$. In \gls{dt}, $\vect(F^\top PF)$ depends on $F$ through $(I_n\otimes F^\top P)\vect(F)$ and its transpose, which gives the same with $F^\top PB_j$ in place of $PB_j$ and hence with the \gls{dt} error matrix. With $F_\oplus^{-\top}(T_{n,n}+I_{n^2})=\tilde F_\oplus^{-\top}$, this yields~\eqref{eq:lyapunov_derivative}.
For fixed $X$, $\vect(FX)=(X\otimes I_n)\vect(F)$ gives $\partial\vect(L_X)/\partial\vect(K_j)=-(T_{n,n}+I_{n^2})(X\otimes B_j)$ in \gls{ct}. In \gls{dt}, $\vect(FXF^\top)$ depends on $F$ through $(FX\otimes I_n)\vect(F)$ and its transpose, which gives the same with $FX$ in place of $X$. With $F_\oplus^{-1}(T_{n,n}+I_{n^2})=\tilde F_\oplus^{-1}$, this yields~\eqref{eq:X_derivative}.

\emph{Proof of Proposition~\ref{prop:Hessian}:} Vectorizing~\eqref{eq:gradient} as $\vect(E_{ii}X)=(X\otimes I_{m_i})\vect(E_{ii})=(I_n\otimes E_{ii})\vect(X)$, the product rule gives
\begin{equation}
H_{ij}=2(X\otimes I_{m_i})\frac{\partial\vect(E_{ii})}{\partial\vect(K_j)}+2(I_n\otimes E_{ii})\frac{\partial\vect(X)}{\partial\vect(K_j)}.
\end{equation}
By~\eqref{eq:X_derivative} and~\eqref{eq:def_sens}, the second term is $2S_{iij}$. In \gls{ct}, $\partial\vect(E_{ii})/\partial\vect(K_j)=\delta_{ij}(I_n\otimes R_{ii})-(I_n\otimes B_i^\top)\,\partial\vect(P_i)/\partial\vect(K_j)$, so~\eqref{eq:lyapunov_derivative} gives
\begin{equation}
\begin{aligned}
(X\otimes I_{m_i})\frac{\partial\vect(E_{ii})}{\partial\vect(K_j)}={}&\delta_{ij}(X\otimes R_{ii})\\
&+(X\otimes B_i^\top)\tilde F_\oplus^{-\top}(I_n\otimes E_{ij}^\top),
\end{aligned}
\end{equation}
whose second term is $S_{iji}^\top$ by~\eqref{eq:def_sens}. In \gls{dt}, $\vect(B_i^\top P_iF)=(F^\top\otimes B_i^\top)\vect(P_i)$ depends on $K_j$ also through $F$. This adds $X\otimes B_i^\top P_iB_j$ and replaces $X\otimes B_i^\top$ by $XF^\top\otimes B_i^\top$, which again gives $S_{iji}^\top$. Collecting terms yields~\eqref{eq:hessian}.

\emph{Proof of Lemma~\ref{lem:margins}:}
Differentiating $Fv_a=\lambda_av_a$ along~\eqref{eq:gradient_dynamics} and multiplying by $w_a^*$ from the left gives $\dot\lambda_a=w_a^*\dot Fv_a$.
By Proposition~\ref{prop:gradient}, \eqref{eq:adaptation} reads $\dot K_i=-2\gamma_iC_i^uE_{ii}XC_i^x$, and~\eqref{eq:def_error} gives $E_{ii}=R_{ii}K_i-B_i^\top P_i\Phi$ with $\Phi:=I$ (\gls{ct}) resp.\ $F$ (\gls{dt}), so $\dot F=-\sum_iB_i\dot K_i$ yields
\begin{equation}\label{eq:lambda_dot}
\dot\lambda_a=\sum_{i\in\mathcal N}2\gamma_i\,w_a^*B_iC_i^u\big(R_{ii}K_i-B_i^\top P_i\Phi\big)XC_i^xv_a .
\end{equation}
We abbreviate the factors in~\eqref{eq:interaction} by $p^i_c:=v_c^*M_iv_c$, $\chi_c:=w_c^*\Sigma_0w_c$, $g^i_{ac}:=w_a^*B_iC_i^uB_i^\top w_c$, and $h^i_{ca}:=v_c^*C_i^xv_a$ for $a,c=1,\dots,n_{\mathrm c}$.
Shrink $\mathcal U$ such that Lemma~\ref{lem:lyap}(c) holds, the preconditioners $C_i^x$ and $C_i^u$ are bounded for all $i\in\mathcal{N}$, and all $\eta_b\le1$.
Since each mode contains at most two eigenvalues, $\sum_{c=1}^{n_{\mathrm c}}\eta(\lambda_c)^{-1}\le2\sum_{b=1}^{n_{\mathrm m}}\eta_b^{-1}$, and Lemma~\ref{lem:lyap}(c) gives $\|P_i\|,\|X\|\le c_1\sum_b\eta_b^{-1}$.
In~\eqref{eq:lambda_dot}, the term with $R_{ii}K_i$ thus contains one blow-up, and the term with $P_i\Phi X$ the product of two.
For the latter, Lemma~\ref{lem:lyap}(c) and $w_b^*v_c=\delta_{bc}$ give $P_iv_c=p^i_c\eta(\lambda_c)^{-1}w_c+O(1)$, and with $\Phi v_c=\varphi_cv_c$ (Definition~\ref{def:interaction}),
\begin{equation}\label{eq:XCv}
\begin{aligned}
XC_i^xv_a&=\sum_{c=1}^{n_{\mathrm c}}\frac{\chi_c\,h^i_{ca}}{\eta(\lambda_c)}\,v_c+O(1),\\
P_i\Phi XC_i^xv_a&=\sum_{c=1}^{n_{\mathrm c}}\frac{p^i_c\chi_c\varphi_ch^i_{ca}}{\eta(\lambda_c)^2}\,w_c+O\Big(\sum_{b=1}^{n_{\mathrm m}}\eta_b^{-1}\Big).
\end{aligned}
\end{equation}
By~\eqref{eq:margins}, $\dot\eta_a=-2\operatorname{Re}(\bar\varphi_a\dot\lambda_a)$, and inserting~\eqref{eq:XCv} into~\eqref{eq:lambda_dot}, with $w_a^*B_iC_i^uB_i^\top w_c=g^i_{ac}$ and $|\varphi_a|\le1$, gives
\begin{equation}\label{eq:eta_expansion}
\dot\eta_a=4\sum_{i\in\mathcal N}\gamma_i\sum_{c=1}^{n_{\mathrm c}}
\frac{p^i_c\chi_c}{\eta(\lambda_c)^2}\operatorname{Re}\big(\bar\varphi_a\varphi_cg^i_{ac}h^i_{ca}\big)
+O\Big(\sum_{b=1}^{n_{\mathrm m}}\eta_b^{-1}\Big).
\end{equation}
Grouping the eigenvalues $\lambda_c$ in~\eqref{eq:eta_expansion} by modes, which share $\eta(\lambda_c)=\eta_b$ for $c\in\{b,b'\}$, yields~\eqref{eq:margin_dyn}.
The speed bound follows from $\|\dot K_i\|\le c_2\|E_{ii}\|\|X\|\le c_3(\sum_{b=1}^{n_{\mathrm m}}\eta_b^{-1})^2\le c_3n_{\mathrm m}\sum_{b=1}^{n_{\mathrm m}}\eta_b^{-2}$, where the last step is the Cauchy--Schwarz inequality.

All quantities in~\eqref{eq:interaction} are continuous up to $K_\partial$, so $D$ extends continuously, and it remains to show $D_{\partial,aa}>0$ for $a=1,\dots,n_{\mathrm m}$.
At $K_\partial$ we have $\bar\varphi_a\varphi_a=|\varphi_a|^2=1$, and $p^i_a,\chi_a>0$ since $M_i\succeq Q_i\succ0$ (Assumption~\ref{ass:cost}) and $\Sigma_0\succ0$.
Further, $g^i_{aa}=\|(C_i^u)^{1/2}B_i^\top w_a\|^2\ge0$ and $h^i_{aa}=v_a^*C_i^xv_a>0$.
For a complex pair, the summand $c=a'$ enters in addition, and the Cauchy--Schwarz inequality for the vectors $(C_i^u)^{1/2}B_i^\top w_a$ and $(C_i^u)^{1/2}B_i^\top\bar w_a$, which have equal length, gives $|g^i_{aa'}|\le g^i_{aa}$.
For $v_a$ and $\bar v_a$ in the $C_i^x$ inner product, it gives $|h^i_{a'a}|=|v_a^\top C_i^xv_a|<h^i_{aa}$, strictly since $v_a$ and $\bar v_a$ are linearly independent.
With $p^i_{a'}=p^i_a$, $\chi_{a'}=\chi_a$, $|\bar\varphi_a\varphi_{a'}|=1$, and $h^i_{a'a}:=0$ for a real mode, we obtain
\begin{equation}\label{eq:D_diag}
\begin{aligned}
D_{\partial,aa}&=4\sum_{i\in\mathcal N}\gamma_ip^i_a\chi_a\big(g^i_{aa}h^i_{aa}+\operatorname{Re}(\bar\varphi_a\varphi_{a'}g^i_{aa'}h^i_{a'a})\big)\\
&\ge4\sum_{i\in \mathcal N}\gamma_i\,p^i_a\chi_a\,g^i_{aa}
\big(h^i_{aa}-|h^i_{a'a}|\big).
\end{aligned}
\end{equation}
The bound~\eqref{eq:D_diag} is positive unless $g^i_{aa}=0$ for all $i$, i.e., $w_a^*[B_1,\dots,B_N]=0$ at $K_\partial$, which~\eqref{eq:pbh} excludes.

\emph{Proof of Lemma~\ref{lem:groupsum}:}
Differentiating $FV=V\Lambda$ and using $W^*F=\Lambda W^*$ and $W^*V=I$ gives $\dot\Lambda=W^*\dot FV+\Lambda W^*\dot V-W^*\dot V\Lambda$.
The last two terms account for the moving basis $V$. A change of basis does not change eigenvalues, so they drop out of the trace and the determinant: by cyclicity, $\tr(\Lambda W^*\dot V)=\tr(W^*\dot V\Lambda)$ and $\tr(\Lambda^{-1}W^*\dot V\Lambda)=\tr(W^*\dot V)$.
With $\frac{d}{dt}\ln|\det\Lambda|=\tr(\Lambda^{-1}\dot\Lambda)$ and $\Phi_{\mathrm c}:=I$ (\gls{ct}) resp.\ $\Lambda$ (\gls{dt}), this yields
\begin{equation}\label{eq:psidot}
\dot\psi=-\tr\big(\Phi_{\mathrm c}^{-1}W^*\dot FV\big).
\end{equation}
For $C_i^x=X^{-1}$, Proposition~\ref{prop:gradient} and~\eqref{eq:adaptation} give $\dot K_i=-2\gamma_iC_i^uE_{ii}$, hence $W^*\dot FV=\sum_i2\gamma_iB_{i,\mathrm c}C_i^uE_{ii}V$.
Shrink $\mathcal U$ to a bounded neighborhood on which Lemma~\ref{lem:lyap} holds.
By Lemma~\ref{lem:lyap}(a) and $W^*V=I$, $P_iV=WP_{i,\mathrm c}+\Delta_iV$. Together with~\eqref{eq:def_error} and $FV=V\Lambda$, $E_{ii}V=R_{ii}K_iV-(B_{i,\mathrm c}^*P_{i,\mathrm c}+B_i^\top\Delta_iV)\Phi_{\mathrm c}$.
Inserting this into~\eqref{eq:psidot}, by cyclicity of the trace, the term with $P_{i,\mathrm c}$ gives $\tr(B_{i,\mathrm c}C_i^uB_{i,\mathrm c}^*P_{i,\mathrm c})=\tr(C_i^uZ_i)$ with $Z_i:=B_{i,\mathrm c}^*P_{i,\mathrm c}B_{i,\mathrm c}\succeq0$, the critical part of $B_i^\top P_iB_i$, so
\begin{equation}\label{eq:push}
\begin{gathered}
\dot\psi=\sum_{i\in\mathcal N}2\gamma_i\big(\tr(C_i^uZ_i)+\rho_i\big),\\
\rho_i:=\tr\big(B_{i,\mathrm c}C_i^uB_i^\top\Delta_iV\big)-\tr\big(\Phi_{\mathrm c}^{-1}B_{i,\mathrm c}C_i^uR_{ii}K_iV\big).
\end{gathered}
\end{equation}

Each remainder is linear in $B_{i,\mathrm c}$, whereas the leading term is quadratic in it and contains the blowing-up $P_{i,\mathrm c}$, so the leading term need not dominate where $B_{i,\mathrm c}$ is small.
With bounded coefficients, $|\rho_i|\le c_1\|B_{i,\mathrm c}C_i^u\|$, and $B_{i,\mathrm c}^*B_{i,\mathrm c}\preceq\lambda_{\min}(P_{i,\mathrm c})^{-1}Z_i$ gives $\|B_{i,\mathrm c}C_i^u\|^2\le\|C_i^u\|\tr(C_i^uZ_i)/\lambda_{\min}(P_{i,\mathrm c})$.
Hence $|\rho_i|\le\kappa_i\tr(C_i^uZ_i)^{1/2}$ with $\kappa_i:=c_1(\|C_i^u\|/\lambda_{\min}(P_{i,\mathrm c}))^{1/2}$, and $\kappa_i\tr(C_i^uZ_i)^{1/2}\le\frac12\tr(C_i^uZ_i)+\frac12\kappa_i^2$ gives
\begin{equation}\label{eq:contribution_bound}
\tr(C_i^uZ_i)+\rho_i\ge\tfrac12\tr(C_i^uZ_i)-\tfrac12\kappa_i^2 .
\end{equation}

It remains to show that the leading term of the player $i$ of~\eqref{eq:Cu_bounds} outweighs all $\kappa_j^2$.
Since $B_{i,\mathrm c}(K_\partial)\neq0$, there is $c_2>0$ with $\|B_{i,\mathrm c}\|\ge c_2$ near $K_\partial$, so $z_i:=\lambda_{\max}(Z_i)\ge c_2^2\lambda_{\min}(P_{i,\mathrm c})$ tends to infinity.
By~\eqref{eq:PM_reduced}, $B_i^\top P_iB_i=Z_i+B_i^\top\Delta_iB_i$ with the second term bounded, so~\eqref{eq:Cu_bounds} gives $\|C_j^u\|\lambda_{\max}((C_i^u)^{-1})\le c(z_i+c_3)$ with $c_3>0$ and, on a smaller neighborhood with $z_i\ge c_3$,
\begin{equation}
\tr(C_i^uZ_i)\ge\frac{\tr Z_i}{\lambda_{\max}((C_i^u)^{-1})}\ge\frac{\|C_j^u\|\,z_i}{c(z_i+c_3)}\ge\frac{\|C_j^u\|}{2c}
\end{equation}
for all $j\in\mathcal N$.
Thus $\kappa_j^2\le2cc_1^2\tr(C_i^uZ_i)/\lambda_{\min}(P_{j,\mathrm c})$, and by Lemma~\ref{lem:lyap}(b), on a smaller neighborhood, $\sum_j\gamma_j\kappa_j^2\le\frac12\gamma_i\tr(C_i^uZ_i)$.
Then~\eqref{eq:push} and~\eqref{eq:contribution_bound} give
\begin{equation}
\dot\psi\ge\sum_{j\in\mathcal N}\gamma_j\big(\tr(C_j^uZ_j)-\kappa_j^2\big)\ge\tfrac12\gamma_i\tr(C_i^uZ_i)>0,
\end{equation}
since $C_i^u\succ0$ and $Z_i\neq0$.

\section*{References}
\balance
\bibliographystyle{IEEEtran}
\bibliography{00_setup/mybibfile}

\end{document}